\documentclass[reqno]{amsart}

\usepackage{amsmath}
\usepackage{amsfonts}
\usepackage{rotating}
\usepackage{bbm}
\usepackage[all,cmtip]{xy}
\usepackage{amscd}
 
\usepackage{tikz-cd}              
\usepackage{tikz}
 \usepackage{pgfplots}
\usepackage{graphicx}
\usepackage{subcaption}
 \usetikzlibrary{arrows}
 \tikzset{>=latex}
\usetikzlibrary{arrows.meta}
\pgfplotsset{compat=1.10}
\usetikzlibrary{decorations.markings}

\usepgfplotslibrary{fillbetween}
\usetikzlibrary{patterns}
\usepackage{mathrsfs}
\usepackage{color}
\usepackage{xcolor}
\usepackage{mathtools}
\usepackage{amssymb}
\usepackage[latin1]{inputenc}
\usepackage{graphicx}
\usepackage{dsfont}
 \usepackage{hyperref}
\usepackage{enumerate}
\usepackage{marginnote}

\usepackage{subcaption}
 \usepackage{comment}

\newtheorem{theorem}{Theorem}[section]

\newtheorem{lemma}[theorem]{Lemma}
\newtheorem{proposition}[theorem]{Proposition}

\theoremstyle{definition}
\newtheorem{definition}[theorem]{Definition}

\newtheorem{example}[theorem]{Example}

\theoremstyle{remark}
\newtheorem{remark}[theorem]{Remark}

\newcommand{\C}{{\mathbb{C}}}

\newcommand{\R}{{\mathbb{R}}}

\newcommand{\Z}{{\mathbb{Z}}}

\renewcommand{\epsilon}{\varepsilon}
\renewcommand{\theta}{\vartheta}

\begin{document}

\title[Dynamical convexity  for real contact manifolds]{Dynamical convexity   for real contact manifolds}

\author[S. Kim]{Seongchan Kim}
   \address{Department of Mathematics Education, Kongju National University, Gongju 32588, Republic of Korea}
   \email {seongchankim@kongju.ac.kr}

\setcounter{tocdepth}{3}

 \begin{abstract}
We study the relation between dynamical convexity and real dynamical convexity for real contact manifolds. For dimensional reasons,   dynamical convexity implies real dynamical convexity in dimension three. We show, however, that this implication fails in general in  higher dimensions. Conversely, in every  odd dimension at least three, real dynamical convexity does not imply dynamical convexity. In the  three-dimensional case,   we   introduce  real weak convexity as a real counterpart of weak convexity and  observe that weak convexity implies real weak convexity, while  the converse does not hold.
  \end{abstract}
   \maketitle

   


\section{Introduction}

Let $\Sigma$ be a $(2n-1)$-dimensional manifold. A contact form on $\Sigma$  is a one-form $\alpha$ satisfying $\alpha \wedge (d\alpha)^{n-1}  \neq 0$ everywhere. Its Reeb vector field $R = R_\alpha$ is uniquely determined by the relations $\alpha(R)=1$ and $d\alpha(R, \cdot)=0.$ The flow of $R$ is called the Reeb flow. A periodic orbit of this Reeb flow is a smooth map $x \colon \R / T \Z \to \Sigma$ for some $T>0$ satisfying $\dot{x}(t) = R(x(t)), \forall t.$ 
 We call the contact form $\alpha$ dynamically convex if either there are no contractible periodic orbits, or $c_1(\ker \alpha)|_{\pi_2(\Sigma)}=0$ and every contractible periodic orbit  has Conley--Zehnder index at least $n+1.$

Dynamical convexity was introduced in   Reeb dynamics  to control   pseudoholomorphic curves.   In dimension three, it played a crucial role in the seminal work of Hofer, Wysocki and Zehnder  \cite{HWZ95} on Reeb flows on strictly convex hypersurfaces in $\R^4$. They proved that every such strictly convex hypersurface is dynamically convex, and that every dynamically  convex Reeb flow on $S^3$ admits a disk-like global surface of section. Consequently,   applying Franks' theorem to the associated first return map yields  either two or infinitely many prime periodic orbits. 
In higher dimensions, dynamical convexity continues to play a central role in multiplicity questions. \c{C}ineli, Ginzburg, and G\"urel  \cite{CGGdyn} proved   that every dynamically convex Reeb flow on a star-shaped hypersurface in $\R^{2n}$ has at least $n$  prime  periodic orbits. Moreover, if the  hypersurface is centrally symmetric and non-degenerate, then there are either exactly $n$ or infinitely many prime  periodic orbits.

 Dynamical convexity also appears in the construction of contact homology. In~\cite{Hutnel16}, Hutchings and Nelson showed that for nondegenerate dynamically convex contact forms in dimension three, the cylindrical contact homology is generically well-defined; in~this setting,  dynamical convexity rules out certain low-index contractible periodic orbits and controls the behavior of holomorphic buildings. Dynamical convexity~was also used by Kwon and Oba to characterize the standard contact sphere among simply connected dynamically convex contact manifolds of dimension at least five admitting a flexible Weinstein filling \cite{Myeonggi}. Further applications of dynamical convexity can be found, for instance, in \cite{D6, D5, D8, D1,D3,D4,D2}.

In dimension three, there  is also a weaker condition, introduced by Hofer, Wysocki and Zehnder \cite{HWZFEF}, which has recently become useful in the construction of finite energy foliations and contact homology. A contact form $\alpha$ on a closed   three-manifold $ \Sigma  $ is called weakly convex if either there are no contractible periodic orbits, or $c_1(\ker \alpha)|_{\pi_2(\Sigma)}=0 $ and every contractible periodic orbit has Conley--Zehnder index at least two. Note that dynamical convexity requires the stronger lower bound $\geq 3.$ Further applications of weak convexity to finite energy foliations, contact homology, and Hamiltonian systems can be found, for example, in \cite{OS, dPHKS24, dPKSS, dPS18, HWZFEF}.

We now turn to the real setting. Let $(\Sigma, \alpha)$ admit   an anti-contact involution $\rho,$ i.e.~an involution satisfying $\rho^* \alpha = - \alpha.$ The triple $(\Sigma, \alpha, \rho)$ is   called a real contact manifold. We   assume that the fixed point set ${\rm Fix}(\rho)$ is non-empty, so that it is a Legendrian submanifold. A periodic (Reeb) orbit $x \colon \R/T\Z \to \Sigma$ is called symmetric if its image is invariant under $\rho.$ Reparametrizing it if necessary, we may assume that 
$\rho \circ x(t) = x(-t), \; t \in  \R / T\Z.$ In particular, $x(0), x(T/2) \in {\rm Fix}(\rho).$ Thus the restriction   $c:=x|_{[0,T/2]}$  is a Reeb chord with  endpoints on ${\rm Fix}(\rho). $ Conversely,   such a Reeb chord $c \colon [0,T/2] \to \Sigma$ determines   a symmetric periodic orbit by doubling:
\[
c^2(t) = \begin{cases} c(t) & t \in [0,T/2] \\ \rho \circ c(T-t) & t \in [T/2,T] \end{cases}
\]

An important point  is that a symmetric periodic orbit $\gamma$ carries   more refined indices than the Conley--Zehnder index, denoted by $\mu_{\rm RS}(\gamma)$ and $\hat{\mu}_{\rm RS}(\gamma)$,  satisfying 
\begin{equation}\label{eq:CZI-I}
\mu_{\rm CZ}(\gamma)=\mu_{\rm RS}(\gamma)+\hat{\mu}_{\rm RS}(\gamma).
\end{equation}
See Lemma \ref{lem:RSCZ}. If these two indices are at least $(n+1)/2$ for every contractible symmetric periodic orbit, then the real contact manifold is called real dynamically convex. See Section \ref{sec:RCD} for more details. Like dynamical convexity, real dynamical convexity is used to obtain lower bounds on the number of   symmetric periodic orbits on certain real contact manifolds. Moreover,   every   strictly convex hypersurface in $\R^{2n}$ that is invariant under complex conjugation is real dynamically convex. See \cite{ETDS}. Thus, in the presence of symmetry, strict convexity implies both dynamical convexity and real dynamical convexity.

The    goal of this paper is to compare dynamical and real dynamical convexity    beyond the strictly convex setting. 
 Identity \eqref{eq:CZI-I} suggests that the two notions need not be equivalent. Dynamical convexity regards a symmetric periodic orbit only as a periodic orbit, and thus loses information  carried by its half-chord, while real dynamical convexity does not contain any information on non-symmetric periodic orbits.
 In dimension three, dynamical convexity implies real dynamical convexity, see Proposition \ref{prop:dcimprde}. The following theorem shows that this implication can fail in  higher dimensions and that the converse can fail even in dimension three.

\begin{theorem}\label{thm:main1} The following assertions hold.
\begin{enumerate}
   \item  In dimension at least five, dynamical  convexity does not imply real dynamical  convexity:   for every $n \geq 3,$ there exist  a contact form $\alpha$ and an anti-contact involution $\rho$ on $S^{2n-1} $  such that $(S^{2n-1},\alpha)$ is dynamically convex, but $(S^{2n-1}, \alpha, \rho)$ is not real dynamically convex. 
\item Real dynamical convexity does not imply dynamical convexity:   for every $n \geq 2,$ there exist a contact form $\alpha$ and an anti-contact involution $\rho$ on $S^{2n-1}$  such that $(S^{2n-1}, \alpha, \rho)$ is real dynamically convex, but has a non-symmetric periodic orbit with $\mu_{\rm CZ}=n-1$; thus   $(S^{2n-1},\alpha)$ is not dynamically convex. 

    \end{enumerate}
\end{theorem}




In Section \ref{sec:3}   we construct the  counterexamples in the preceding theorem by  perturbing the standard contact form on $S^{2n-1}$ near suitably chosen Hopf fibers. The construction for (1) is motivated by   the example of Ginzburg and Macarini \cite[Section 5]{GM21} and the one for (2) is based on  Bourgeois' argument \cite[Section 2.2]{Bour}. 

For completeness,  we introduce a notion of real weak convexity for $3$-dimensional Reeb flows. For dimensional reasons (see the paragraph following Proposition \ref{prop:dcimprde}), a  contractible symmetric periodic orbit   with $\mu_{\rm CZ}=2$ satisfies    $\{ \mu_{\rm RS} ,\hat{\mu}_{\rm RS} \}=\{  \frac{1}{2}, \frac{3}{2}\}.$ Motivated by these two possible cases, we call a three-dimensional real contact manifold $(\Sigma, \alpha, \rho)$ real weakly convex if every contractible symmetric periodic orbit $\gamma$ satisfies   
\[
\min\{\mu_{\rm RS}(\gamma),\hat{\mu}_{\rm RS}(\gamma)\} \geq \frac{1}{2}, \qquad \max\{\mu_{\rm RS}(\gamma),\hat{\mu}_{\rm RS}(\gamma)\} \geq \frac{3}{2}.
\]
In Definition \ref{def:wRDC} we impose these lower bounds on the two indices in either order.  Example \ref{eq:remarkwedr} shows that neither alternative can be omitted. 
 \begin{figure}[t]
		\begin{center}
			\begin{tikzpicture}[scale=0.8]
            \begin{scope}[xshift=-4cm] 
           
           \begin{scope}[xshift=-0.45cm, yshift=-0.2cm]  \draw[thick, rounded corners=8pt]   (-1.8,-1.5) rectangle (3.2,2.5);
             \fill[white]  (-1.45,2.7) rectangle (2.95,1.8);
           \node at (0.75,2.5) {\footnotesize Real Dynamical Convexity};
             \end{scope}

              \begin{scope} [xshift=0.45cm, yshift=0.2cm]
               \draw[thick, rounded corners=8pt]   (-3.2 ,-2.5) rectangle (1.8,1.5);
                              \fill[white]  (-2.1,-2) rectangle (0.7, -2.7);
\node at (-0.7,-2.5) {\footnotesize Weak Convexity};
\end{scope}

 \draw[thick, rounded corners=8pt]   (-3.5,-3.2) rectangle (3.4,3.3);
             \fill[white]  (-2.0,3.5) rectangle (1.9,2.8);
           \node at (0,3.3) {\footnotesize   Real Weak Convexity};

                            \draw[thick, rounded corners=8pt]   (-1.9,-1.2) rectangle (1.9,1.2);
  \fill[white]  (-1.8,1.3) rectangle (1.8 ,1);
\node at (-0,1.1) {\footnotesize Dynamical Convexity};

                            \draw[thick, rounded corners=8pt]   (-1.5 ,-0.5) rectangle (1.5 ,0.5);
  \fill[white]  (-1.4,0.4) rectangle (1.4 ,0.8);
\node at (-0,0.5) {\footnotesize Strict Convexity};

\node at (0,-4.2) {In dimension $3$};

 \end{scope}

  \begin{scope}[xshift=4cm]
  
           \begin{scope}[xshift=-0.5cm]  \draw[thick, rounded corners=8pt]   (-1.8,-1.5) rectangle (3.2,2.5);
             \fill[white]  (-1.45,2.7) rectangle (2.95,1.8);
           \node at (0.75,2.5) {\footnotesize Real Dynamical Convexity};
             \end{scope}

              \begin{scope}[xshift=0.5cm] 
               \draw[thick, rounded corners=8pt]   (-3.2 ,-2.5) rectangle (1.8,1.5);
                              \fill[white]  (-2.55,-1.8) rectangle (1.15, -2.7);
\node at (-0.7,-2.5) {\footnotesize Dynamical Convexity};
\end{scope}
               
                            \draw[thick, rounded corners=8pt]   (-1.5,-1) rectangle (1.5,1);
  \fill[white]  (-1.3,1.1) rectangle (1.3 ,0.9);
\node at (-0,1) {\footnotesize Strict Convexity};

\node at (0,-4.2) {In dimension $\geq 5$};

 \end{scope}

			\end{tikzpicture}
		\end{center}
        \label{Fig:comparision}
	\end{figure}
    
By the argument following Proposition \ref{prop:dcimprde}, weak convexity implies real weak convexity.   On the other hand, in dimension $3$,   Theorem \ref{thm:main1} (2) provides a real contact manifold $(S^3, \alpha, \rho)$ that is real dynamically convex, but admits a non-symmetric periodic orbit with $\mu_{\rm CZ}=1.$   Since real dynamical convexity implies real weak convexity, we conclude that real weak convexity in general does not imply weak convexity. As shown in Example \ref{eq:remarkwedr} and Theorem \ref{thm:main1} (2) with $n=2,$  weak convexity and real dynamical convexity are independent. 



\subsection*{Acknowledgements} The author acknowledges   support  by the National Research Foundation of Korea (NRF) grant funded by the Korea government (MSIT) (No.\ RS-2025-16070003).


\subsection*{AI disclosure}   The mathematical ideas and proof strategies are due to the author. AI tools assisted with  generating figures, language refinement, simplifying parts of the proofs, and  clarifying the expositions. The author  has verified the computations and takes full responsibility for the content of this paper.




\section{Indices of periodic orbits}

\subsection{Robbin--Salamon index}

We recall the definition of the Robbin--Salamon index \cite{RS93}. See also   \cite[Chapter 10]{FvK18book}.
Let ${\rm Lag}(\R^{2n}, \omega_0)$ be the collection of all Lagrangian subspaces of $(\R^{2n}, \omega_0).$ Fix $V  \in {\rm Lag}(\R^{2n}, \omega_0)$ and choose a smooth path $\Lambda \colon [a, b] \to {\rm Lag}(\R^{2n}, \omega_0).$ A point $t_0 \in [a,b]$ is called a crossing of $\Lambda$ if $V \cap \Lambda(t_0) \neq \{ 0 \}.$  Let $t_0 \in [a,b]$ be a crossing. Pick any Lagrangian complement $W \in {\rm Lag}(\R^{2n}, \omega_0)$ satisfying $\R^{2n}=\Lambda(t_0)\oplus W.$ 
Then for each   $x \in V \cap \Lambda(t_0),$  we find a unique smooth path $y_x(t) \in W$ defined for $t$ close to $t_0$ such that $x+y_x(t) \in \Lambda(t) .$ We then define the crossing form  by the following quadratic form on $V \cap \Lambda(t_0)$:
\[
C(\Lambda, V, t_0)(x):= \frac{d}{dt} \bigg|_{t=t_0} \omega_0(x, x + y_x(t) ), \quad x \in V \cap \Lambda(t_0) .
\]
This is independent of the choice of the   complement $W$ of $\Lambda(t_0).$ If $C(\Lambda, V, t_0)$ is non-degenerate, then  $t_0$ is said to be   regular. Suppose that $\Lambda$ admits only regular crossings. Then the Robbin--Salamon index of $\Lambda$ with respect to $V$ is defined by
\[
\mu_{\rm RS}(\Lambda, V):= \frac{1}{2}{\rm sgn}C(\Lambda, V, a) + \sum_{\substack{a<t_0<b \\ \text{crossing}}}  {\rm sgn} C(\Lambda, V, t_0) + \frac{1}{2}{\rm sgn}C(\Lambda, V, b) \in \frac{1}{2}\Z.
\]
Here, ${\rm sgn}$ denotes the signature of the quadratic form, i.e.~the difference between the numbers of positive and negative eigenvalues. Since regular crossings are isolated, the above sum is finite. 
An endpoint that is not a crossing contributes zero.

For a general path, one uses a perturbation with fixed endpoints and only regular crossings. 
Among the properties of the Robbin--Salamon index, we only present the following, which will be used in the sequel:
\begin{enumerate}

    \item (Homotopy) 
 Let $\Lambda_s \colon [a,b] \to {\rm Lag}(\R^{2n}, \omega_0),$ $s \in [0,1],$ be a homotopy of Lagrangian paths. If   $\dim(\Lambda_s(a) \cap V)$ and $\dim(\Lambda_s(b) \cap V)$ are independent of $s,$ then $\mu_{\rm RS}(\Lambda_s, V)$ is also independent of $s.$


    \item (Catenation) For   $\Lambda  \colon [a , b ] \to {\rm Lag}(\R^{2n}, \omega_0)  $ and for $c\in (a,b),$   
\[
\mu_{\rm RS}(\Lambda |_{[a,c]}, V)+\mu_{\rm RS}(\Lambda |_{[c,b]}, V) = \mu_{\rm RS}(\Lambda , V).
\]



    \item (Product) $\mu_{\rm RS}(\Lambda_1 \oplus \Lambda_2 , V_1 \oplus V_2) = \mu_{\rm RS}(\Lambda_1, V_1)+\mu_{\rm RS}(\Lambda_2, V_2).$

    \item (Naturality) For a $2n \times 2n$ symplectic matrix $\Phi,$ 
    \[
    \mu_{\rm RS}(\Phi \Lambda, \Phi V ) = \mu_{\rm RS}(\Lambda, V).
    \]

\end{enumerate}

\subsection{The Conley--Zehnder indices of periodic orbits}

Let $(\Sigma,   \alpha)$ be  a $(2n-1)$-dimensional contact manifold and set $\xi=\ker \alpha.$    Let $ \gamma \colon \R / T \Z \to \Sigma$ be a periodic orbit of the Reeb flow  $\phi_R^t$. Since the linearized flow $D\phi_R^t $ respects the splitting $T\Sigma = \R R \oplus \xi,$ we have $D\phi_R^t |_{\xi} \colon \xi \to \xi.$ The periodic orbit $\gamma$ is called non-degenerate if $1$ is not an eigenvalue of the linearized Poincar\'e return map $D\phi_R^T(\gamma(0))|_{\xi}.$

If a periodic orbit $\gamma \colon \R / T\Z \to \Sigma$ is contractible, then we take a smooth capping disk $u \colon \mathbb{D} \to \Sigma,$ where $\mathbb{D}=\{z \in \C \mid \lvert   z \rvert \leq 1\},$    and then a symplectic  trivialization $\tilde{\Phi} \colon \mathbb{D} \times \R^{2n-2} \to  u^*\xi,$ which  restricts to  a symplectic trivialization $\Phi \colon \R/T\Z \times \R^{2n-2} \to \gamma^* \xi.$ Then we obtain the path of $(2n-2) \times (2n-2)$ symplectic matrices
\[
\Psi_\gamma(t):= \Phi(Tt)^{-1} D\phi_R^{Tt} (\gamma(0)) |_{\xi}\Phi(0) , \quad t \in [0,1],
\]
satisfying $\Psi_\gamma(0)={\rm Id}.$ Note that $\det (\Psi_\gamma(1)- {\rm Id}) \neq 0$ if and only if $\gamma$ is non-degenerate.  This determines a path of Lagrangian subspaces 
\[
\Gamma_{{\gamma}}(t):=\Gamma_{\Psi_{\gamma}(t)} \in {\rm Lag}(\R^{2n-2} \oplus \R^{2n-2}, -\omega_0 \oplus \omega_0), \quad t \in [0,1],
\]
 where $\Gamma_A:=\{ (x , Ax) \mid x \in \R^{2n-2}\}$ is the graph of a  matrix $A.$ The Conley--Zehnder index of  a non-degenerate contractible periodic orbit $\gamma  $ with   respect to the trivialization $\Phi$ is defined by
 \[
 \mu_{\rm CZ}(\gamma; \Phi):=\mu_{\rm RS}(\Gamma_{\gamma},  \Delta),
 \]
where $\Delta:=\Gamma_{\rm Id} \subset \R^{2n-2} \times \R^{2n-2}$ denotes the diagonal.
This is independent of  the capping disk and of the trivialization if $c_1(\xi)|_{\pi_2(\Sigma)}=0.$ See, for instance, \cite[Lemma 15.2.2]{FvK18book}. In this case we suppress the trivialization from the notation.

In the degenerate case, we define the Conley--Zehnder index via the spectral flow following Hofer, Wysocki and Zehnder  \cite{HWZ95}. This gives the lower semi-continuous extension of the Conley--Zehnder index. See also \cite[Chapter 11]{FvK18book} and \cite[Section 1.2]{GM21}. 
Note that the Robbin--Salamon index $\mu_{\rm RS}(\Gamma_\gamma, \Delta)$ is also defined for a degenerate contractible periodic orbit.  With this convention, by \cite[Lemma 4.10]{McL16} and the homotopy and catenation properties,
we have
\[
\mu_{\rm CZ}(\gamma)=\mu_{\rm RS}(\Gamma_\gamma, \Delta)-\frac{1}{2}\dim\ker (\Psi_\gamma(1)-{\rm Id}) .
\]
See also \cite[Section 2.3]{CZ26CZ}.
In particular, the two indices differ by at most $n-1.$ 

\begin{example}\label{exam:CZ}
Consider the following path of symplectic matrices   
\[
\Psi_a(t) = e^{2\pi i a t} = \begin{pmatrix} \cos (2 \pi a t) & - \sin (2 \pi a t) \\ \sin (2 \pi a t) & \cos (2 \pi a t) \end{pmatrix}  \quad 0 \leq t \leq 1,\;\;-1\leq a \leq 1.
\]
Suppose   that $a \neq 0.$ The path $\Gamma_{\Psi_a}$ has a unique crossing at $t=0$ if $0< \lvert a \rvert <1$ and two crossings at $t=0,1$ if $\lvert a \rvert=1.$ Let $t=t_0$ be a crossing. Choose   the Lagrangian complement $W = \{ (w, -w) \mid w \in \R^2\}$ of $\Delta.$ Then for each $z=(x,x) \in \Gamma_{\Psi_a(t_0)}\cap \Delta = \Delta,$ the unique $w_z(t) = ( y_x(t), -y_x(t)) \in W$ such that $z+ w_z(t) \in \Gamma_{\Psi_a(t)}$ satisfies $\Psi_a(t) ( x + y_x(t)) = x-y_x(t).$ By differentiating   both sides at $t=t_0$ we find 
$\dot{y}_x(t_0) = -\frac{1}{2}\dot{\Psi}_a(t_0)x = -  \pi aJ_0 x.$
Thus, we obtain $  C(\Gamma_{\Psi_a}, \Delta, t_0)(x,x)= 
2 \pi a \lvert x\rvert^2 ,$ 
which is a crossing form of signature $2\, {\rm sign}(a).$ 
In the case $a=0,$ the path $\Gamma_{\Psi_a}$ is constant, so its Robbin--Salamon index is equal to zero. Therefore, we have
\[
\mu_{\rm RS}(\Gamma_{\Psi_a},\Delta) = \begin{cases}  2 \, {\rm sign}(a) & \text{ if }\lvert a\rvert= 1,\\   0 & \text{ if }a =0,\\ {\rm sign}(a) & \text{ if } 0< \lvert a\rvert  <1  . \end{cases}
\]
Since  $\dim \ker (\Psi_a(1)-{\rm Id}) =    2$    if $a \in \{ -1,0,1\}$ and equals $0$ otherwise,
we conclude 
\[
\mu_{\rm CZ}(\Psi_a) = \begin{cases}  -3 & \text{ if }a=-1, \\ -1 & \text{ if }-1 <a \leq 0, \\  1 &\text{ if } 0<a\leq 1.       \end{cases}
\]
\end{example}
\subsection{The Robbin--Salamon  indices of symmetric periodic orbits}\label{sec:RCD}

Let $(\Sigma, \alpha, \rho)$ be a $(2n-1)$-dimensional real contact manifold with $\mathcal{L}={\rm Fix}(\rho) \neq \emptyset.$

Let $\gamma \colon \R / T\Z \to \Sigma$ be a  symmetric periodic orbit parametrized as $\rho(\gamma(t))=\gamma(-t)$ and set $c:=\gamma|_{[0,T/2]}.$ 
Assume that $\gamma  $ is contractible as a symmetric periodic orbit, meaning that    the class $[c] \in \pi_1(\Sigma, \mathcal{L})$ is trivial. In this case, we find a  $\rho$-invariant capping disk $u \colon \mathbb{D} \to \Sigma,$  satisfying $u \circ I  = \rho \circ u,$ where $I (z) =\bar{z}.$ By  \cite[Lemma 3.10]{UrsJungsoo}, there is a real symplectic trivialization $\tilde{\mathfrak{T}} \colon \mathbb{D} \times \R^{2n-2} \to u^*\xi,$ i.e.~a symplectic trivialization such that $d\rho(u(z))|_{\xi}  \circ  {\mathfrak{T}}_z ={\mathfrak{T}}_{\bar{z}} \circ I_{n-1} ,$ where $\mathfrak{T}_z:=\tilde{\mathfrak{T}}(z, \cdot)$ and 
\begin{equation}\label{eq:II}
I_{n-1} = \begin{pmatrix} {\rm Id}_{\R^{n-1}} & 0 \\ 0 & - {\rm Id}_{\R^{n-1}} \end{pmatrix}
\end{equation}
Note that $I=I_1.$ 
In this trivialization the tangent spaces of   $\mathcal{L}$ become $L_0=\R^{n-1} \times \{ 0 \} .$ Fix $L_1=\{ 0 \} \times \R^{n-1} = J_0L_0  ,$ a Lagrangian complement of $L_0.$ We denote by $\mathfrak{T}_\gamma \colon \R/T\Z \times \R^{2n-2} \to \gamma^* \xi$ the restriction of $\tilde{\mathfrak{T}}.$ We then obtain the associated path of $(2n-2) \times (2n-2)$ symplectic matrices
\[
\Xi_{\gamma}(t):=\mathfrak{T}_\gamma(Tt)^{-1} D\phi_R^{Tt}(\gamma(0))|_{\xi} \mathfrak{T}_\gamma(0), \qquad t \in [0,1] 
\]
satisfying $\Xi_\gamma(0)={\rm Id}.$ 
It was shown in \cite[Proposition  3.7]{UrsJungsoo} that the symmetric periodic orbit $\gamma$ is non-degenerate if and only if $\Xi_\gamma(\frac{1}{2})L_j \cap L_j = \{ 0 \},$   $j=0,1.$ 
 For each $j=0,1,$   $\gamma$ is said to be  $L_j$-nondegenerate if  $\Xi_\gamma(\frac{1}{2})L_j \cap L_j = \{ 0 \}.$  When $\gamma$ is both $L_0$- and $L_1$-nondegenerate,   we define the two Robbin--Salamon indices of $\gamma$ with respect to the trivialization $\mathfrak{T}$ by
 \[
 \mu_{\rm RS}(\gamma;\mathfrak{T}):=\mu_{\rm RS}(\Xi_\gamma |_{[0,1/2]} L_0,L_0), \qquad \hat{\mu}_{\rm RS}(\gamma;\mathfrak{T}):=\mu_{\rm RS}(\Xi _\gamma |_{[0,1/2]}L_1,L_1).
 \]
These definitions are independent of the choice of the trivialization if the Maslov class $\mu_{\mathcal{L}}\colon \pi_2(\Sigma, \mathcal{L}) \to \Z$ vanishes. See, for instance, \cite[Section 2]{OhI}. In this case, we suppress the trivialization from the notation.

As with the Conley--Zehnder index, we extend these   to degenerate symmetric periodic orbits via   spectral flow as in \cite[Definition 4.2]{ETDS}. 
In particular, we have 
\begin{equation}\label{eq:dimfnevaluetaks}
\mu_{\rm RS}(\gamma),\; \hat{\mu}_{\rm RS} (\gamma)\in \Z +\frac{n-1}{2}
\end{equation}

\begin{lemma}\label{lem:RSCZ} Let $\gamma$ be a contractible symmetric periodic orbit. Then we have
 \begin{align*}
\mu_{\rm RS}(\gamma)&=\mu_{\rm RS}(\Xi_\gamma|_{[0,1/2]} L_0,L_0)-\frac{1}{2}\dim (\Xi_\gamma(1/2) L_0 \cap L_0),\\
\hat{\mu}_{\rm RS}(\gamma)&=\mu_{\rm RS}(\Xi_\gamma|_{[0,1/2]} L_1,L_1)-\frac{1}{2}\dim (\Xi_\gamma(1/2) L_1 \cap L_1).
\end{align*}
Moreover,   identity \eqref{eq:CZI-I} holds in the degenerate case as well.

\end{lemma}
\begin{proof}

Since $\Xi_\gamma$ is symplectic, we can write $\dot{\Xi}_\gamma= J_0 S \Xi_\gamma$ for a path of symmetric matrices $S=S(t).$ Consider the perturbation
\[
\dot{\Xi}_s = J_0(S - s {\rm Id})\Xi_s, \qquad \Xi_s(0)={\rm Id}.
\]
For either boundary condition $v(0), v(\frac{1}{2})\in L_j,$ the domain of the operator  $A_S = -J_0 \frac{d}{dt}-S(t)$ is unchanged under the perturbation. Since $A_{S-s{\rm Id}}=A_S+s{\rm Id},$~each eigenvalue $\lambda$ of $A_S$ is shifted to $\lambda+s$ with the same eigenspace under the perturbation. Since the spectrum is discrete (see \cite[Section 4.1.2]{ETDS}), for sufficiently small $s>0,$ all negative eigenvalues remain negative, while any zero eigenvalue  is shifted to $s.$ Therefore, by \cite[Theorem 4.1, Equation (4.4) and Definition 4.2]{ETDS}, we have
\[
\mu_{\rm RS}(\gamma)=\mu_{\rm RS}( \Xi_s|_{[0,1/2]}L_0, L_0), \quad\hat{\mu}_{\rm RS}(\gamma)=\mu_{\rm RS}( \Xi_s|_{[0,1/2]}L_1, L_1).
\]

To compare the Robbin-Salamon indices before and after the perturbation, we set   $\Lambda_0(r):=\Xi_r(\frac{1}{2})L_0,$ $0 \leq r \leq s.$ Then by the homotopy and catenation properties 
\[
\mu_{\rm RS}(\Xi_s|_{[0,1/2]} L_0, L_0) = \mu_{\rm RS}(\Xi_\gamma|_{[0,1/2]} L_0, L_0)+\mu_{\rm RS}(\Lambda_0, L_0).
\]
Thus, it suffices to show that
\begin{equation}\label{eq:sldih}
\mu_{\rm RS}(\Lambda_0, L_0) = -\frac{1}{2}\dim (\Xi_\gamma(1/2)L_0 \cap L_0).
\end{equation}
Since $\Xi_r$ is $L_0$-nondegenerate for every $r \in (0,s],$ provided that $s>0$ is sufficiently small, the only possible crossing of $\Lambda_0$ with respect to $L_0$ occurs at $r=0.$ 
If $\Lambda_0(0) \cap L_0=\{0\},$ then we are done. Otherwise, to compute the corresponding crossing form
$C(\Lambda_0, L_0,0),$ defined on $\Lambda_0(0)\cap L_0  = \Xi_\gamma(\frac{1}{2})L_0 \cap L_0,$ we take $\Xi_\gamma(\frac{1}{2}) v \in  \Xi_\gamma(\frac{1}{2})L_0 \cap L_0,$ where  $v \in L_0 \cap \Xi_\gamma(\frac{1}{2})^{-1}L_0.$
We then set $z_v(t)=\Xi_\gamma(t)v$ and $w_v(t)=\partial_s|_{s=0}\Xi_s(t)v $ 
 so that   $\dot{z}_v=J_0 S z_v$ and $\dot{w}_v= J_0 S w_v - J_0 z_v.$ Using the fact that $S$ is symmetric, we find 
$\frac{d}{dt} \omega_0(z_v , w_v )  =-\lvert z_v \rvert^2,$
and hence by the definition of the crossing form 
\begin{align*}
C(\Lambda_0, L_0, 0)(\Xi_\gamma(\tfrac{1}{2})v)&= \omega_0 \left( \Xi_\gamma(\tfrac{1}{2})v, \partial_r |_{r=0} \Xi_r(\tfrac{1}{2})v \right)\\
&= \omega_0( z_v(\tfrac{1}{2}), w_v(\tfrac{1}{2}))\\
&= - \int_0^{1/2} \lvert z_v(t)\rvert^2 dt,
\end{align*}
where the last identity follows from $w_v(0)=0.$ Thus, the crossing form is negative-definite, implying that \eqref{eq:sldih} holds.  The same   applies when considering $L_1.$

Since   $S(1-t) = I_{n-1}S(t)I_{n-1},$ the same  holds for $S-s{\rm Id}.$ Hence, by uniqueness of solutions, we have $\Xi_s(1-t)=I_{n-1} \Xi_s(t) I_{n-1} \Xi_s(1).$ Moreover, 
we have $\mu_{\rm CZ}(\gamma)=\mu_{\rm RS}(\Gamma_{\Xi_s},\Delta)$ for sufficiently small $s>0.$ See, for instance, \cite[Section 3.2]{D6}. Applying \cite[Proposition 4.3]{ETDS} to $\Xi_s,$ we obtain identity \eqref{eq:CZI-I}.    This completes the proof.
\end{proof}

\begin{definition}[{\cite[Definition 4.4]{ETDS}}] A $(2n-1)$-dimensional real contact manifold $(\Sigma, \alpha, \rho)$ is called real dynamically convex if either  there are no contractible symmetric periodic orbits, or the Maslov class $\mu_{\mathcal{L}}\colon \pi_2(\Sigma, \mathcal{L}) \to \Z$ vanishes  and every contractible symmetric periodic orbit $\gamma$ satisfies the lower bounds
\[
\mu_{\rm RS}(\gamma) ,\;\hat{\mu}_{\rm RS}(\gamma) \geq \frac{n+1}{2}.
\]
    
\end{definition}


Note that  $c_1(\xi)|_{\pi_2(\Sigma)}=0$ implies $\mu_{\mathcal{L}}=0.$ See \cite[Theorem 3.3.8]{KC01}.

\begin{proposition}\label{prop:dcimprde}
    Let $(\Sigma, \alpha, \rho)$ be a three-dimensional real contact manifold such that  $c_1(\xi)|_{\pi_2(\Sigma)}= 0 .$  If a contractible symmetric periodic orbit $\gamma$ satisfies $\mu_{\rm CZ}(\gamma) \geq 3,$ then $\mu_{\rm RS}(\gamma) ,\;\hat{\mu}_{\rm RS}(\gamma) \geq \frac{3}{2}.$ In particular, dynamical convexity implies real dynamical convexity in dimension three. 
\end{proposition}
\begin{proof}
Let $\gamma$ be a contractible symmetric periodic orbit with $\mu_{\rm CZ}(\gamma) \geq 3.$ Applying  \cite[Proposition  3.8]{UrsJungsoo} to the nondegenerate perturbation $\Xi_s$ in the proof of Lemma \ref{lem:RSCZ}, we have $\lvert \mu_{\rm CZ}(\gamma) - 2\mu_{\rm RS}(\gamma)\rvert \leq 1. $ It follows from \eqref{eq:CZI-I} that $\lvert \mu_{\rm RS}(\gamma)-\hat{\mu}_{\rm RS}(\gamma)\rvert \leq 1. $ Hence, 
$\min \{ \mu_{\rm RS}(\gamma), \hat{\mu}_{\rm RS}(\gamma)\} \geq \frac{1}{2}( \mu_{\rm CZ}(\gamma)-1) \geq 1.$ 
Since $\mu_{\rm RS}$ and   $\hat{\mu}_{\rm RS}$ take values in $\Z +\frac{1}{2} $ by \eqref{eq:dimfnevaluetaks}, both $\mu_{\rm RS}(\gamma)$ and $\hat{\mu}_{\rm RS}(\gamma)$ are at least $\frac{3}{2},$ completing  the proof.
\end{proof}

  Let $(\Sigma, \alpha, \rho)$ be a three-dimensional real contact manifold.  Recall that $(\Sigma, \alpha)$ is weakly convex if   either there are no contractible periodic orbits, or $c_1(\xi)|_{\pi_2(\Sigma)}=0$ and every contractible periodic orbit has $\mu_{\rm CZ} \geq 2.$  By the same reasoning as in the proof of the above proposition,  if a contractible symmetric periodic orbit satisfies $\mu_{\rm CZ}=2,$ then either $(\mu_{\rm RS}, \hat{\mu}_{\rm RS})=(\frac{1}{2}, \frac{3}{2})$ or $(\mu_{\rm RS}, \hat{\mu}_{\rm RS})=(\frac{3}{2}, \frac{1}{2}).$ Motivated by this fact, we define a real counterpart of weak convexity as follows.

\begin{definition}\label{def:wRDC}  A three-dimensional real contact manifold $(\Sigma, \alpha, \rho)$ is called real weakly   convex if either there are no contractible symmetric periodic orbits, or  the Maslov class $\mu_{\mathcal{L}}\colon \pi_2(\Sigma, \mathcal{L}) \to \Z$  vanishes  and every contractible symmetric periodic orbit satisfies at least one of the following two lower bound alternatives 
\[
\mu_{\rm RS}(\gamma) \geq \frac{1}{2} ,\; \;\hat{\mu}_{\rm RS}(\gamma) \geq \frac{3}{2} \quad \text{ or } \quad \mu_{\rm RS}(\gamma) \geq \frac{3}{2} ,\; \;\hat{\mu}_{\rm RS}(\gamma) \geq \frac{1}{2}.
\]
    
\end{definition}

  Thus weak convexity implies real weak convexity. As noted in the introduction,  the converse does not hold in general.

\begin{example}\label{eq:remarkwedr}
We provide a concrete example showing that     both alternatives in Definition \ref{def:wRDC} can occur. For completeness, we include the  details. 

Consider the  Hamiltonian $H(x_1, x_2, y_1, y_2) = \frac{1}{2}(y_1^2 +y_2^2)+V(x_1, x_2)$ with
\[
    V(x_1,x_2) = \frac{1}{2}x_1^2  - \frac{1}{4}x_2^2 + \frac{1}{4}x_2^4.
    \]
    Throughout this example, we use the convention $\iota_{X_H}\omega_0=dH.$
The origin is a critical point    of saddle-center type and the only critical point of $H$ on   $H^{-1}(0).$ The singular level $H^{-1}(0)$ contains two singular subsets $S_0 = H^{-1}(0)\cap \{ x_2 \geq 0\}$ and $S_0'=H^{-1}(0) \cap \{ x_2 \leq 0\},$  each homeomorphic to $S^3 $ and meeting only  at the origin.

We claim that both  $S_0$ and $S_0'$ are strictly convex. By symmetry, it suffices to consider $S_0.$ By \cite[Theorem 1]{Sal2004}, the claim holds if and only if 
\[
\mathcal{I}:=-2V (V_{x_1x_1}V_{x_2x_2}-V_{x_1x_2}^2) + V_{x_1x_1}V_{x_2}^2+V_{x_2x_2}V_{x_1}^2 - 2V_{x_1}V_{x_2}V_{x_1x_2 }>0
\]
on  $\pi(S_0) \setminus \{0\},$ where $\pi(x_1, x_2, y_1, y_2)=(x_1, x_2).$ A direct computation shows that 
\[
\mathcal{I}(x_1, x_2) = \frac{1}{2} x_2^4\left( \frac{3}{2}  -   x_2^2\right)  .
\]
On $\pi(S_0)\setminus \{ 0 \},$ we have $0<x_2 \leq 1,$ and hence $\frac{3}{2}-x_2^2 \geq \frac{1}{2}>0,$ proving the claim.

Consider the radial vector field $Y = \frac{1}{2}r\partial_r.$ We compute
\[
dH(Y) = \frac{1}{2} (y_1^2+y_2^2) +V(x_1, x_2) +\frac{1}{4}x_2^4=H+\frac{1}{4}x_2^4.
\]
Hence, for $E>0,$ the Liouville vector field $Y$ is transverse to the regular level $H^{-1}(E) \cong S^3,$ and $\alpha_E:= \iota_Y \omega_0 |_{H^{-1}(E)}$ is a contact form on it. By \cite[Proposition 4.3]{dPKSS},    $H^{-1}(E)$  is weakly convex   for  $E>0.$ Moreover,  the Lyapunov orbit  $\gamma_E = \{ x_1^2 +y_1^2 = 2E, \; x_2=y_2=0\}$  is non-degenerate and the unique periodic orbit with $\mu_{\rm CZ}=2 $ up to time shift. All other periodic orbits satisfy $\mu_{\rm CZ}\geq 3.$

We now consider two anti-symplectic involutions
\[
\rho^+ (x_1, x_2, y_1, y_2)=(-x_1, x_2, y_1, -y_2), \quad \rho^- (x_1, x_2, y_1, y_2)=(x_1, -x_2, -y_1,  y_2).
\]
Since $H \circ \rho^\pm = H$ and $Y$ is invariant under both $\rho^\pm,$  these two involutions restrict to anti-contact involutions on $(H^{-1}(E), \alpha_E).$ By abuse of notation, we denote these restrictions again by $\rho^\pm.$ 
Observe that the Lyapunov orbit $\gamma_E$ is symmetric with respect to both $\rho^\pm.$     We write $\gamma_E^\pm$  for the   orbit $\gamma_E$ viewed as a $\rho^\pm$-symmetric periodic orbit.
 Note  that $X_H = -(E+ x_2^4/4)R_{\alpha _E}$ on $H^{-1}(E).$ Since $x_2=0$ along $\gamma_E,$ 
 the differential of $E+ x_2^4/4$ on the energy surface vanishes there. Hence, 
 we have  $D\phi_{-H}^t(z) |_{\ker\alpha_E} = D\phi_{R_{\alpha_E}}^{Et}(z)|_{\ker \alpha_E}$ along $\gamma_E.$ Thus, we can regard  $\gamma_E$ as a Hamiltonian orbit to compute the Robbin--Salamon indices. 
Take a parametrization
\[
\gamma_E(t) = ( \sqrt{2E} \sin t, 0, -\sqrt{2E}\cos t,0), \quad  0 \leq t \leq 2\pi.
\]
Then $\rho^+ \circ \gamma_E(t) =\gamma_E(-t)$ and $\rho^- \circ \gamma_E(t) = \gamma_E(\pi -t).$ In particular, $\gamma_E(0), \gamma_E(\pi) \in {\rm Fix}( \rho^+)$ and $\gamma_E(\pi/2), \gamma_E(3\pi/2) \in {\rm Fix}(\rho^-),$  so the corresponding   chords are given by $c^+:=\gamma_E|_{[0,\pi]}$ and $c^-:=\gamma_E|_{[\pi/2, 3\pi/2]},$ respectively.

We define three vector fields 
\begin{align*}
    X_1 &:=g \cdot (-y_2,  y_1, -V_{x_2},  V_{x_1})\\
    X_2&:= g \cdot (V_{x_2}, -V_{x_1}, -y_2, y_1)\\
    X_3&:= g \cdot (-y_1, -y_2,  V_{x_1},  V_{x_2}),
\end{align*}
where $g = ( V_{x_1}^2 + V_{x_2}^2 + y_1^2 +y_2^2)^{-1/2}.$ For every $z \in H^{-1}(E),$
\[
T_z H^{-1}(E) = {\rm span} \{ X_1(z), X_2(z), X_3(z) \}.
\]
Moreover,   $X_3$ is parallel to the Reeb vector field.  Define the bundle isomorphism
\[
{\rm pr} \colon \ker \alpha_E \to {\rm span}\{X_1, X_2\}, \;\;   v_1 X_1 + v_2 X_2 + v_3 X_3  \mapsto v_1X_1 + v_2 X_2.
\]
 Set 
 \[
 \tilde{X}_j :={\rm pr}^{-1}(X_j) = X_j  - \frac{\alpha_E(X_j)}{\alpha_E(X_3)}X_3,  \quad j=1,2.
 \]
 Since $\omega_0(\tilde{X}_1, \tilde{X}_2)=1,$ the pair $(\tilde{X}_1, \tilde{X}_2)$ provides  a global symplectic trivialization 
 \[
 \mathfrak{T} \colon H^{-1}(E) \times \C \to \ker\alpha_E, \;\; (z,a_1 + i a_2) \mapsto a_1 \tilde{X}_1(z) + a_2 \tilde{X}_2(z).
 \]
 A direct computation shows that
 \[
 D\rho^\pm (X_1) = X_1 \circ \rho^\pm, \quad D\rho^\pm(X_2) = - X_2 \circ \rho^\pm, \quad D\rho^\pm(X_3) = -X_3 \circ \rho^\pm,
 \]
and thus
\[
D\rho^\pm( \tilde{X}_1) = \tilde{X}_1 \circ \rho^\pm, \quad D\rho^\pm(\tilde{X}_2) = -\tilde{X}_2 \circ \rho^\pm.
\]
Hence,   $\mathfrak{T}$ is symmetric with respect to both $\rho^+ $ and $\rho^-.$ In this trivialization, the actions of $D\rho^\pm |_{\ker \alpha_E}$ are represented by complex conjugation $I(q,p)=(q,-p).$ 
In particular, for every $z \in {\rm Fix}(\rho^\pm),$ we have
\[
T_z{\rm Fix}(\rho^\pm)
=\ker(D\rho^\pm(z)-{\rm Id})
=\R\tilde X_1(z)
=\mathfrak T_z(L_0).
\]

Along $\gamma_E$ we have  
\[
\tilde{X}_1(t) = X_1(t) = ( 0, -\cos t, 0,  \sin t), \quad \tilde{X}_2 (t)=X_2(t) = ( 0, - \sin t, 0,-\cos t).
\]
Since
\[
DX_{-H}( \gamma_E(t)) = J _0{\rm Hess}_{\gamma_E(t)}(H) = \begin{pmatrix} 0& 0& -1& 0 \\ 0& 0& 0& -1 \\ 1 & 0 & 0 & 0 \\ 0 & -\frac{1}{2} & 0 & 0 \end{pmatrix}
\]
we have, in the basis $\{\partial_{x_2},\partial_{y_2}\}$ of $\ker \alpha_E$ along $\gamma_E,$
\[
D\phi_{-H}^t (\gamma_E(0)) |_{\ker \alpha_E } = \begin{pmatrix}
     \cosh(t/\sqrt{2})   &-\sqrt{2}\sinh(t/\sqrt{2}) \\  - \frac{1}{\sqrt{2}}\sinh(t/\sqrt{2}) &   \cosh(t/\sqrt{2})
\end{pmatrix}  
\]
In the trivialization $\mathfrak{T},$  this becomes   the path of $2 \times 2$ symplectic matrices
\[
\Xi(t)= \begin{pmatrix} C(t) \cos t +\frac{1}{\sqrt{2}}S(t) \sin t & -C(t) \sin t  - \sqrt{2}S(t)\cos t \\ C(t) \sin t - \frac{1}{\sqrt{2}}S(t) \cos t & C(t) \cos t - \sqrt{2} S(t) \sin t \end{pmatrix}
\]
where $C(t) = \cosh(t/\sqrt{2})$ and $S(t) = \sinh(t/\sqrt{2}),$ satisfying $\Xi(0)={\rm Id}.$

By the above argument, the path corresponding to the $\rho^+$-chord  $c^+$ is  
\[
\Xi^+(t):=\Xi(t)  , \;\; \; 0 \leq t \leq \pi,
\]
and that corresponding to the $\rho^-$-chord $c^-$ is the shifted and normalized path 
 \[
  \Xi^-(t):=\Xi(t+ \pi/2)\Xi(\pi/2)^{-1}, \;\; \; 0 \leq t \leq \pi. 
\]
  A direct computation shows that $\Xi^-(t)= J_0^{-1}\Xi^+(t)J_0.$
Then by the naturality of the Robbin--Salamon index, we have
\[
\mu_{\rm RS} (\gamma_E^+ ) = \hat{\mu}_{\rm RS} (\gamma_E^-), \qquad \hat{\mu}_{\rm RS} (\gamma_E^+) = \mu_{\rm RS} (\gamma_E^-).
\]
Since $\mu_{\rm CZ}(\gamma_E)=2,$ 
it suffices by \eqref{eq:CZI-I} to show that $\mu_{\rm RS}(\gamma_E^+)=\frac{1}{2}.$  Write  
\[
\Xi^+ (t) = \begin{pmatrix} a^+(t) & b^+(t) \\ c^+(t) & d^+(t) \end{pmatrix}
\]
A point $t  \in [0,\pi]$ is a crossing of $(\Xi^+\R,\R)$ if and only if  $c^+(t )=0.$ 
For $0<t<\pi/2,$ $c^+(t)=0$ is equivalent to  $\tan t = (1 / \sqrt{2})\tanh(t/\sqrt{2}).$ However, this is not possible since $\tan t > t > (1 / \sqrt{2})\tanh(t/\sqrt{2})$ on this interval. For $\pi/2 \leq t \leq \pi,$ we have $c^+(t)>0.$ Thus, $t=0$ is the unique crossing. Since $a^+(0)=1$ and $\dot{c}^+(0)=\frac{1}{2},$ the corresponding crossing form is $x \mapsto \frac{1}{2}x^2,$ and hence $\mu_{\rm RS}(\gamma_E^+)=\frac{1}{2}.$  
Summarizing, we have $(\mu_{\rm RS},\hat{\mu}_{\rm RS})=(\frac{1}{2},\frac{3}{2})$ for $\gamma_E^+$ and   $(\mu_{\rm RS},\hat{\mu}_{\rm RS})=(\frac{3}{2},\frac{1}{2})$ for $\gamma_E^-.$

 \end{example}

 \section{Proof of Theorem \ref{thm:main1}}\label{sec:3}

In this section we construct the real contact manifolds $(S^{2n-1}, \alpha, \rho)$ asserted in Theorem \ref{thm:main1} by perturbing the contact form near Hopf fibers.

 Consider the unit sphere $S^{2n-1} \subset  \C^n \equiv \R^{2n} $ with the  contact form $\alpha_0 =\frac{1}{\pi} \lambda_0 |_{S^{2n-1}},$
where $\lambda_0 = \frac{1}{2} \sum_{j=1}^n x_j dy_j - y_j dx_j$ is the Liouville form.  We normalize the standard contact form by the constant factor  $\frac{1}{\pi},$ so that the Reeb flow of $\alpha_0$ is  the Hopf flow   $\varphi^t(z) = e^{2 \pi i t}z,\; z = (z_1, \ldots, z_n),$ and every Hopf fiber  has minimal period $1.$ Denote by $\Pi \colon S^{2n-1} \to \C \mathbb{P}^{n-1}$ the  Hopf  projection.

Consider complex conjugation $\rho (z_1, \ldots, z_n) = (\bar{z}_1 ,\ldots, \bar{z}_n) .$ 
 By abuse of notation, its restriction to $S^{2n-1}$ is denoted by the same letter. Then $(S^{2n-1}, \alpha_0, \rho)$ is a real contact manifold. The fixed point set is given by
\[
  {\rm Fix}(\rho) = S^{2n-1} \cap \R^n = S^{n-1}.
\]
 A direct computation shows that  $\rho  \circ \varphi^{-t} \circ \rho  = \varphi^t.$ Hence $\rho$   descends to the involution $\hat{\rho}  \colon   \C \mathbb{P}^{n-1} \to  \C \mathbb{P}^{n-1},$ satisfying $\Pi \circ \rho = \hat{\rho} \circ \Pi.$  
 Its fixed point set is 
 \[
 {\rm Fix}(\hat{\rho})=  \R \mathbb{P}^{n-1}.
 \]

 Define $\mathcal{M}:=  \Pi^{-1}({\rm Fix}(\hat{\rho})).$ 
Since the Hopf fiber $\Pi^{-1}(p)$ is invariant under   $\rho$ if and only if $p \in {\rm Fix}(\hat{\rho}),$ we have the following statement. 

\begin{lemma}\label{lem:symmHopffibersdd}
    The set $\mathcal{M}$ is the union of all Hopf fibers intersecting $ {\rm Fix}(\rho) $ precisely at two points, i.e.~symmetric Hopf fibers.
\end{lemma}

 We normalize the Fubini--Study form $\omega_{\rm FS}$ on $\C \mathbb{P}^{n-1}$ by requiring $\Pi^* \omega_{\rm FS} = d\alpha_0.$ With this normalization we have
$\int_{\C\mathbb{P}^1}\omega_{\rm FS}=1.$ 
A direct computation shows that $\hat{\rho}^*\omega_{\rm FS}=-\omega_{\rm FS}.$ In other words, $(\C\mathbb{P}^{n-1}, \omega_{\rm FS}, \hat{\rho})$ is a real symplectic manifold.

\subsection{Dynamically convex, but not real dynamically convex}\label{sec:DCNOTRCD}

Fix $n \geq 3.$ To prove Theorem \ref{thm:main1} (1), we begin with the contact form due to  Ginzburg and Macarini \cite[Section 5]{GM21}, choosing the distinguished Hopf fiber $\gamma$ over a point in $\R \mathbb{P}^{n-1} .$ 
We  then perturb the contact form near $\gamma,$ so that  $\mu_{\rm CZ}(\gamma)$ increases from  $n-1$ to $n+1$, while   $\mu_{\rm RS}(\gamma)$ remains equal to $(n-1)/2.$ We also show that every other periodic orbit of the perturbed flow satisfies $\mu_{\rm CZ} \geq n+1.$ 

Let $z_0=(0,\ldots, 0,1)\in{\rm Fix}(\rho)\subset S^{2n-1},$ and set $w_0:=\Pi(z_0)\in {\rm Fix}(\hat{\rho})=\R \mathbb{P}^{n-1}.$ Choose the symmetric Hopf fiber $\gamma=\Pi^{-1}(w_0)$ over $w_0,$ parametrized by $\gamma(t)=e^{2\pi i t}z_0,$ $t \in \R/\Z.$ 
We first introduce coordinates near $\gamma.$ Consider an open ball   $\mathcal{B}:=\{ z \in \C^{n-1} : \pi \lvert z\rvert^2 <\frac{1}{2}\}$
 and the tubular neighborhood  $\mathcal{V}:=\{w=(w_1, \ldots, w_n) \in S^{2n-1} : \lvert w_n\rvert^2 >\frac{1}{2}\}$ of $\gamma.$ We define the diffeomorphism
 \[
 \Phi \colon \mathcal{B} \times \R / \Z \to \mathcal{V}, \quad (z,t)\mapsto e^{2\pi it} ( \sqrt{\pi}z, \sqrt{ 1-\pi\vert z \rvert^2}).
 \]
 Note that $\Phi(0,t)=\gamma(t).$ A direct computation shows that 
\[
\Phi^*\alpha_0 = \lambda + dt, \qquad \rho \circ \Phi(z,t)=\Phi(\bar{z}, -t),
\]
 where $\lambda$ is the  Liouville form on $\C^{n-1},$ given in the coordinates $z_j= q_j+ip_j$ by $\lambda =\frac{1}{2}\sum_{j=1}^{n-1} q_j dp_j - p_j dq_j.$
Let $\mathcal{U}:=\Pi(\mathcal{V}) \subset \C\mathbb{P}^{n-1}$ and define $\sigma\colon \mathcal{B} \to \mathcal{V}$ by $\sigma(z):=\Phi(z,0).$ Since the Hopf fibers in $\mathcal{V}$ are precisely the curves $t \mapsto \Phi(z,t)$ for fixed $z \in \mathcal{B},$ each of them intersects $\sigma(\mathcal{B})$ transversely precisely at one point. Thus, the map $\psi := \Pi \circ \sigma \colon \mathcal{B} \to \mathcal{U}$ is a diffeomorphism satisfying $\psi(0)=w_0.$ Since $\Pi ^* \omega_{\rm FS} = d\alpha_0$ and $\sigma^*\alpha_0=\lambda,$ we have
$\psi^*\omega_{\rm FS} = \sigma^* \Pi^* \omega_{\rm FS} = \sigma^*d\alpha_0 = d\lambda.$
We also have
$\hat{\rho}\circ \psi(z) = \Pi \circ \rho \circ \sigma(z) = \Pi \circ \sigma(\bar{z}) = \psi(\bar{z}).$ 
It follows that $(\mathcal{U}, \psi^{-1})$ is a Darboux chart centered at $w_0$ in which $\hat{\rho}$ is given by complex conjugation.

In what follows, using $\psi$ and $\Phi,$ we identify 
$\mathcal{U}$ with $\mathcal{B}$ and $\mathcal{V}$ with $\mathcal{B} \times \R /\Z.$ In these coordinates, we have $\Pi (z,t)=z, \;   \rho(z,t)=(\bar{z},-t)$ and $\hat{\rho}(z)=\bar{z}.  $
   Fix a sufficiently small rational number $\varepsilon\in (0,1)$ and   define, following \cite[Section 5]{GM21},
 \begin{equation}\label{eq:functionG}
 G (z) := - \left( F(z_1 )+F( z_2 )^2 +\varepsilon \sum_{j=3}^{n-1}   F(z_j) \right) ,  
 \end{equation}
where $z=(z_1, \ldots, z_{n-1})\in\C^{n-1}$ and  $F(\zeta)=\pi \lvert \zeta\rvert^2,$  with the last term omitted for  $n=3.$ Since  $G \leq 0,$  $G^{-1}(0)=\{0\},$ and $G \to -\infty$ as $\lvert z \rvert \to \infty,$ we find $r_0 \in (0,\frac{1}{2})$ such that    $ \{-G \leq  r_0\} \subset \mathcal{B}.$   
Let  $f \colon \R \to \R$ be a smooth function satisfying
\begin{itemize}
    \item $f(0)=1$ and $f'(0)=1$; 
    \item   $0< f'(r)<1$ and $f''(r)>0$ for every $r \in (-r_0,0) $;
    \item $f(r)=C$ for every $r \leq -r_0,$ where $C >1-r_0>\frac{1}{2}.$
\end{itemize}
Define $\hat{H} =  f \circ G$ inside the chosen Darboux chart and extend it by the constant~$C$ outside the chart. This extension is smooth by the choice of $r_0.$  By abuse of notation, we denote the extension again by $\hat{H} \colon \C \mathbb{P}^{n-1} \to \R.$ It is  invariant under $\hat{\rho} $ since $G(z)=G(\bar{z}).$  
Denote the lift to $S^{2n-1}$ by $ {H} := \hat{H} \circ \Pi \colon S^{2n-1} \to \R  $   and define  
\[
\beta:=\frac{1}{ {H}}\alpha_0.
\]
Since $H$ is $\rho$-invariant,   the triple $(S^{2n-1}, \beta, \rho)$ is a real contact manifold. Since $H=1$ and $dH=0$ along $\gamma,$ we have $R_\beta = R_{\alpha_0}$ along $\gamma,$ implying that $\gamma$ is   also a symmetric periodic orbit of $R_\beta$ of minimal period one.

For   $r_0>0$ sufficiently small, it follows from   \cite[Lemmas 5.2 and 5.3]{GM21}  that  $\beta$ is index-positive in the sense of \cite[Section 5]{GM21}, $\mu_{\rm CZ}(\gamma) =n-1$ and    every other periodic orbit of $\beta$ satisfies $\mu_{\rm CZ} \geq n+1.$  The rationality of $\varepsilon$ is used in the proof of index-positivity, see \cite[Section 6.2]{GM21}.


We now perturb $\beta$ near $\gamma.$   As in \cite[Section 5]{GM21} we first pass to $\R \mathbb{P}^{2n-1}$ and then lift the perturbed contact form to $S^{2n-1}.$
Let $\iota \colon S^{2n-1} \to S^{2n-1},  \; z \mapsto -z$ 
denote the antipodal map and $ {\pi} \colon S^{2n-1} \to \R\mathbb{P}^{2n-1}$ denote the quotient projection, satisfying $ {\pi} \circ \iota =  {\pi}.$ 
Since $\iota^*\alpha_0 = \alpha_0,$  $\iota^*\beta = \beta$ and $\rho \circ \iota = \iota \circ \rho,$ the contact forms $\alpha_0$ and $\beta$   descend to   contact forms $\bar{\alpha}_0$ and $\bar{\beta}$ on $\R \mathbb{P}^{2n-1}$ such that $\pi^* \bar{\alpha}_0 = \alpha_0$ and $\pi^* \bar{\beta}=\beta,$ and complex conjugation $\rho$ descends to an anti-contact involution  $\bar{\rho}$ on $\R\mathbb{P}^{2n-1}$  satisfying    $\bar{\rho} \circ  {\pi}= {\pi} \circ \rho.$ 
Since $\Pi \circ \iota = \Pi,$ there is a smooth projection   $\bar{\pi} \colon \R \mathbb{P}^{2n-1} \to \C\mathbb{P}^{n-1}$ such that $\Pi  = \bar{\pi} \circ   {\pi} .$   It satisfies     $\bar{\pi} \circ \bar{\rho} = \hat{\rho} \circ  \bar{\pi} $ and $\bar{\pi}^*\omega_{\rm FS}=d\bar{\alpha}_0.  $  

\vspace{0.5em}
\noindent
\begin{minipage}[c]{0.68\textwidth}
\centering
$\begin{tikzcd}[column sep=4em, row sep=3em]
S^{2n-1}
  \arrow[r,"\pi"]
  \arrow[rr,bend left=15,"\Pi"{pos=0.52}]
  \arrow[d,"\rho"']
&
\mathbb{RP}^{2n-1}
  \arrow[r,"\bar\pi"]
  \arrow[d,"\bar\rho"']
&
\mathbb{CP}^{n-1}
  \arrow[d,"\hat\rho"]
\\
S^{2n-1}
  \arrow[r,"\pi"']
  \arrow[rr,bend right=15,swap,"\Pi"{pos=0.52}]
&
\mathbb{RP}^{2n-1}
  \arrow[r,"\bar\pi"']
&
\mathbb{CP}^{n-1}
\end{tikzcd}$
\end{minipage}
\hfill
\begin{minipage}[c]{0.3\textwidth}
\centering
$\begin{gathered}
\pi^*\bar\beta=\beta \\[0.2em]
\pi^*\bar\alpha_0=\alpha_0 \\[0.2em]
\Pi^*\omega_{\mathrm{FS}}=d\alpha_0 \\[0.3em]
\bar\pi^*\omega_{\mathrm{FS}}=d\bar\alpha_0
\end{gathered}$
\end{minipage}
\vspace{0.5em}

Since $\Phi(z, t+\frac{1}{2}) = -\Phi(z,t),$ the map $\pi \circ \Phi$ induces a diffeomorphism
\[
\bar{\Phi} \colon \mathcal{B} \times \R / \tfrac{1}{2}\Z \to \pi(\mathcal{V}), \quad (z,t) \mapsto \pi(\Phi(z,t)).
\]
In particular, $\bar{\gamma}(t) :=\pi (\gamma(t)),$ $t\in \R/\tfrac{1}{2}\Z,$ is a symmetric periodic orbit of $R_{\bar{\beta}}$ of minimal period $\frac{1}{2}.$ 
In these coordinates, we have
\[
\bar{\beta} = \frac{\lambda + dt}{\hat{H}(z)}, \qquad \bar{\rho}(z,t)=(\bar{z},-t).
\] 
Following   \cite[Lemma 5.4]{GM21}, we put $\bar{\beta}$ in the local normal form.  

\begin{lemma}\label{lem:coordinateham}
There exist a $\bar{\rho}$-invariant tubular neighborhood $\mathcal{W}$  of $\bar{\gamma}  $ and coordinates $(x,t) \in \mathcal{B}' \times \R/\frac{1}{2}\Z$ on $\mathcal{W},$ where  $\mathcal{B}'   \subset \C^{ n-1}$ denotes an open neighborhood of the origin, such that 
\[
 \bar{\beta}  = \lambda  + K(x)  dt, \qquad \bar{\rho}(x, t)=(\bar{x}, -t), \qquad \bar{\gamma} (t)=(0,t),
\]
where $K \colon \mathcal{B}' \to \R$ is a smooth time-independent Hamiltonian satisfying 
\[
K (0)=1, \;\;\;\; dK (0)=0 \quad \text{ and } \quad K( \bar{x})=K(x).
\]
\end{lemma}
\begin{proof}     Consider the map
\begin{equation}\label{eq:PSI}
\Psi \colon \mathcal{B} \to \C^{n-1} , \quad z \mapsto \hat{H}(z)^{-1/2} \, z   
\end{equation}
Since $\hat{H}(0)=1,$ we have $\Psi(0)=0$ and $D\Psi(0)={\rm Id},$ and hence  there is a sufficiently small open ball $\mathcal{B}_0 \subset \mathcal{B}$ centered at the origin such that $\Psi|_{ \mathcal{B}_0}$ is a diffeomorphism  onto its image. Set $\mathcal{B}' :=\Psi( \mathcal{B}_0). $ Since $\hat{H}$ is invariant under complex conjugation, we also have $\Psi(\bar{z})=\overline{\Psi(z)}.$ In particular, $\mathcal{B}'$ is invariant under complex conjugation. 
We    introduce coordinates $(x,t)$ on $\mathcal{W}:=\bar{\Phi}(\mathcal{B}_0 \times \R/\frac{1}{2}\Z)$ by setting $x=\Psi(z)$ and define \[
K \colon \mathcal{B}' \to \R, \quad x \mapsto \hat{H}( \Psi^{-1}(x))^{-1}.
\]
A direct computation shows that $\Psi^*\lambda=\lambda/\hat{H}.$ Hence, in these coordinates,  
$ \bar{\beta} = \lambda + K(x)dt$ and $\bar{\rho}(x,t)=(\bar{x},-t).$ 
Moreover, since $\hat{H}(0)=1, d\hat{H}(0)=0,$ and $\Psi$ commutes with complex conjugation, we have $K(0)=1,  dK(0)=0$ and  $K(\bar{x})=K(x),$  completing the~proof.
\end{proof}
 
Recall that we use  the convention $\iota_{X_F}\omega=dF.$  
In the coordinates $(x,t)$ of Lemma \ref{lem:coordinateham},  we have $d\bar{\beta}=d \lambda + dK\wedge dt,$ and hence $\iota_{\partial_t +X_K} d\bar{\beta}=\iota_{X_K} d\lambda- dK=0.$ Thus,
\[
R_{\bar{\beta}}=\frac{ \partial_t +X_K}{K +\lambda(X_K)}.
\]
Since $K(0)=1$ and $dK(0)=0,$ after shrinking $\mathcal{B}'$ if necessary, we have $K+\lambda(X_K)>0$ on $\mathcal{B}'.$ Hence,   $t$ is strictly increasing along the Reeb trajectory near $\bar{\gamma}.$  Therefore, we may parametrize the Reeb trajectory through $(x_0,0)\in \mathcal{W}$ by $t$ and write it as $t \mapsto (x(t),t).$ Since $\dot{x}(t)=X_K(x(t)),$ we have   $x(t)=\phi_K^{t}(x_0).$ It follows that the first return map $P$ of the Reeb flow of $\bar{\beta}$ to $\mathcal{B}' \times \{ 0 \}$ near $\bar{\gamma}(0)$ is given by $P=\phi_K^{1/2}.$
 

Let $ T = \frac{1}{2}$ be the minimal period of $\bar{\gamma}.$ Write $x_j = q_j+ ip_j$ and consider 
\[
S(q_1, p_1, \ldots, q_{n-1} ,p_{n-1} ) =-\frac{1}{2} (   p_1 ^2 +  p_2 ^2)
\]
on $\mathcal{B}'.$ Its local Hamiltonian flow is given by
\begin{equation}\label{eq:floworS}
\phi_S^t = U(t)  \oplus U(t) \oplus {\rm Id}_{2(n-3)}, \qquad U(t) =\begin{pmatrix} 1 & -t \\ 0 & 1 \end{pmatrix}.
\end{equation}
Choose    a smooth conjugation-invariant bump function $\mathfrak{b} \colon \mathcal{B}' \to \R,$ which is identically one near the origin and has compact support in a sufficiently small neighborhood of the origin.   We also choose a smooth non-decreasing function $\chi \colon [0,T] \to [0,T] $ such that $\chi =0$ near $0,$ $\chi=T/2$ near $T/2,$ and $\chi=T$ near $T.$  Moreover, we assume that $\chi'(t)=\chi'(T-t)$ for every $t \in [0,T].$ We extend $\chi$ smoothly to $\R$ by $\chi(t+T)=\chi(t)+T.$ Then  $\chi(T-t)=T-\chi(t)$ and   $\chi'$ is $T$-periodic and satisfies   $\chi'(-t)=\chi'(t).$ 

Fix $\varepsilon_0>0$ sufficiently small. For $ 0 < \varepsilon'\leq \varepsilon_0,$  we set, as in \cite[Section 5]{GM21}, 
\[
K_t^{\varepsilon'}(x):=K ( x ) + \varepsilon' \chi'(t) \mathfrak{b}(x)S( \phi_K^{-t}(x)) , \quad t \in [0,\frac{T}{2}].
\]
The second term above is extended by zero outside the support of $\mathfrak{b}.$ We extend $K_t^{\varepsilon'}$ to $[0,T]$ by setting
$K^{\varepsilon'}_{T-t}(x)=K_t^{\varepsilon'}(\bar{x})$ for $0 \leq t \leq T/2,$
and then  to $\R$ by $T$-periodicity.  
 Since $\chi'=0 $ near $0$ and $T/2$ and $K(\bar{x})=K(x),$ this extension is smooth. 
By construction, $K^{\varepsilon'}_{-t}(\bar{x})=K^{\varepsilon'}_t(x)$ for all $t \in \R.$ 
We set $K_t^0=K.$

 After decreasing $\varepsilon_0>0$ if necessary, $ \lambda + K_t^{\varepsilon'} dt$ is a local contact form. 
Indeed, since $K+\lambda(X_K)>0$ and the perturbation is compactly supported, we have $K_t^{\varepsilon'}+\lambda(X_{K_t^{\varepsilon'}})>0$ for every $0 \leq \varepsilon' \leq \varepsilon_0.$ Thus, $t$ is strictly increasing along the Reeb trajectories in $\mathcal{W}.$ 
 Since the perturbation is supported away from the boundary of $\mathcal{W},$ this local contact form glues to $\bar{\beta}$ outside $\mathcal{W}.$  Therefore, we obtain a contact form $\bar{\beta}_{\varepsilon'} $ on $\R \mathbb{P}^{2n-1} $ satisfying $\bar{\rho}^* \bar{\beta}_{\varepsilon'} = -\bar{\beta}_{\varepsilon'}.$ 
Let $\beta_{\varepsilon'}=\pi^* \bar{\beta}_{\varepsilon'}$ be the lift of $\bar{\beta}_{\varepsilon'}$ to $S^{2n-1},$ which is a $\rho$-anti-invariant contact form.  On $\pi^{-1}(\mathcal{W}),$ we use the coordinates $(x,t) \in \mathcal{B}' \times \R /\Z,$ given by $(x,t) \mapsto \Phi(\Psi^{-1}(x),t).$ In these coordinates, we have
\[
\beta_{\varepsilon'} = \lambda + K_t^{\varepsilon'} dt, \qquad \rho(x,t)=(\bar{x},-t).
\]
Since $K_t^{\varepsilon'}(0)=1$ and $d K_t^{\varepsilon'}(0)=0,$ the periodic orbit $\gamma$ is still a symmetric periodic orbit of $\beta_{\varepsilon'}$ of minimal period one.


Denote by $P_{\varepsilon'}$ the first return map of the Reeb flow of $\bar{\beta}_{\varepsilon'}$ to $\mathcal{B}' \times \{ 0 \}$ in $\R \mathbb{P}^{2n-1}$ near $\bar{\gamma}(0).$ Since $t$ is strictly increasing along the Reeb trajectory and $t \in \R/T\Z,$   
\[
P_{\varepsilon'}=\phi^T_{K ^{\varepsilon'}}, \qquad  P_0=P=\phi_K^{T}.
\]
As in the proof of \cite[Lemma 6.8]{GM21}, we define the Hamiltonian $B_t=\varepsilon' \chi'(t)S.$ For $0 \leq t \leq T/2,$ near the origin where $\mathfrak{b}\equiv 1,$ we have
$K_t^{\varepsilon'}=K+B_t \circ \phi_K^{-t} ,$ which gives
\begin{equation}\label{eq:later1}
\phi_{K^{\varepsilon'}}^t = \phi_K^t \circ \phi_B^t =\phi_K^t \circ \phi_S^{\varepsilon'\chi(t)}.
\end{equation}
By continuous dependence on initial conditions, the above identities hold on a common neighborhood of the origin for all $0 \leq \varepsilon'\leq \varepsilon_0.$

\begin{lemma}\label{lem:P}
  For $  \varepsilon' \in [0,  \varepsilon_0],$ the first return map $P_{\varepsilon'}$ of the Reeb flow of $\bar{\beta}_{\varepsilon'}$~satisfies  
  \[
  P_{\varepsilon'} = \phi_S^{\varepsilon' T/2} \circ P \circ \phi_S^{\varepsilon' T/2}
  \]
  on a neighborhood of the origin in $\mathcal{B}' \times \{ 0 \}.$
\end{lemma}
\begin{proof}
Let $x \colon [0,T] \to \mathcal{B}'$ be a Hamiltonian trajectory of $K_t^{\varepsilon'}$ with $x(0)=x_0,$ where $x_0$ is sufficiently close to the origin.     Since $K^{\varepsilon'}_{T-t}(\bar{x}) =K^{\varepsilon'}_t (x)$ and complex conjugation is anti-symplectic, the map $t \mapsto \overline{x(T-t)}$ is also a trajectory of $K_t^{\varepsilon'}$ with initial value $\overline{P_{\varepsilon'}(x_0)}.$ By uniqueness,
\begin{equation}\label{eq:sodg8oh}
\phi^{T-t}_{K^{\varepsilon'}}(x_0)=\overline{ \phi^t_{K^{\varepsilon'}}( \overline{P_{\varepsilon'}(x_0)}  )  }, \quad 0 \leq t \leq \frac{T}{2}.
\end{equation}
At $t=T/2,$ since $\chi(T/2)=T/2,$ $\overline{\phi_K^t(\bar{x})}=\phi_K^{-t}(x),$ and $\overline{\phi_S^t(\bar{x})}=\phi_S^{-t}(x),$ we have
\[
\phi_K^{T/2} \circ \phi_S^{\varepsilon' T/2} =\phi_K^{-T/2} \circ \phi_S^{-\varepsilon' T/2} \circ P_{\varepsilon'}.
\]
Since $P=\phi_K^T,$ this completes the proof.   
\end{proof}

On $S^{2n-1}$, the fiber coordinate $t$ has period $2T=1.$ Since $K_t^{\varepsilon'}$ is $T$-periodic, the transverse flow from $t=T$ to $t=2T$ is again given by $P_{\varepsilon'}.$ Thus, the first return map of the Reeb flow of $\beta_{\varepsilon'}$ to $\mathcal{B}' \times \{0\}$ near $\gamma(0)$ is given by  $P_{\varepsilon'}^2 = (\phi_S^{\varepsilon' T/2} \circ P \circ \phi_S^{\varepsilon' T/2})^2.$


\begin{lemma}\label{lem:indexmgama}
For $0<\varepsilon' \leq \varepsilon_0$ the indices of $\gamma$ as a periodic orbit of $\beta_{\varepsilon'}$ are  
\[
 \mu_{\rm RS}(\gamma )=\frac{n-1}{2}, \qquad \hat{\mu}_{\rm RS}(\gamma )=\frac{n+3}{2}, \qquad \mu_{\rm CZ}(\gamma)=n+1.
\]
\end{lemma}
\begin{proof}

For each $s \in [0, \varepsilon'],$  consider the perturbed local contact form $\lambda + K_t^s dt$ on $\mathcal{W}.$ As above, we extend it by gluing to $\bar{\beta}$ outside $\mathcal{W}$ and lift to $S^{2n-1}.$ This provides a family $\{\beta_s\}_{s \in [0, \varepsilon']}$ of $\rho$-anti-invariant contact forms on $S^{2n-1} $ with $\beta_0=\beta.$  Since $K_t^s(0)=1$ and $dK_t^s(0)=0,$ the periodic orbit $\gamma $ remains a symmetric periodic orbit of $\beta_s$ for every $s.$  It follows that $\beta_s  = dt$ along $\gamma .$ Set $\xi_s :=\ker \beta_s.$ We then have  
\[
\xi_s|_{\gamma } = \ker dt, \qquad  d\beta_s |_{\xi_s|_{\gamma}} = d\lambda .
\]
Note that these are independent of $s.$

Choose a smooth family of $d\beta_s$-compatible almost complex structures $J_s$ such that $d\rho \circ J_s = -J_s \circ d\rho$ and $J_0=i.$  
In the local coordinates $(x,t)$ on $\pi^{-1}(\mathcal{W})\cong \mathcal{B}' \times \R /\Z,$ we define   an $s$-independent symmetric unitary trivialization $\mathfrak{T}_{\rm loc} \colon \R / \Z \times \R^{2n-2} \to \gamma^*\xi_s$ as follows. Write $x_j= q_j + ip_j.$ For $t \in \R/\Z$ and  $v,w \in \R^{n-1},$ we set 
\[
 \mathfrak{T}_{\rm loc }(t) (v,w):=\sum_{j=1}^{n-1} v_j \partial_{q_j }+ w_j \partial_{p_j } |_{\gamma  (t)}.
\]
  Since $\rho(x,t)=( \bar{x},-t),$ we have $ d\rho(\gamma(t)) \circ \mathfrak{T}_{\rm loc}(t) = \mathfrak{T}_{\rm loc}(-t) \circ I_{n-1}, $
where $I_{n-1}(v,w)=(v,-w).$ 
The associated family of paths of  symplectic matrices is denoted by
\[
\Xi_s^{\rm loc}(t):=\mathfrak{T}_{\rm loc}(  t)^{-1} D\phi_{\beta_s}^{t }(\gamma(0))|_{\xi_s} \mathfrak{T}_{\rm loc}(0), \quad t \in [0, 1].
\]

Recall that 
\[
R_{\beta_s} = \frac{\partial_t + X_{K_t^s}}{K_t^s+\lambda(X_{K_t^s})},
\]
and hence $R_{\beta_s}(0,t)=\partial_t.$ Thus, the Reeb time agrees with $t$ along $\gamma.$ Since the Reeb flow preserves $\xi_s$ and $\xi_s|_{\gamma}=\ker dt,$ to compute $\Xi_s^{\rm loc}(t),$ it suffices to linearize the $x$-component of $R_{\beta_s}$ at $x=0.$ Since $K_t^s(0)=1$ and $X_{K_t^s}(0)=0,$ we have
\[
D_x \left( \frac{X_{K_t^s}}{K_t^s+\lambda(X_{K_t^s})}\right)(0) = D_x X_{K_t^s}(0).
\]
Since $\mathfrak{T}_{\rm loc}$ is defined using the local coordinates $(x,t),$ we have, in these coordinates, 
\[
D\phi_{\beta_s}^t(\gamma(0))\mathfrak{T}_{\rm loc}(0)v=(\Xi_s^{\rm loc}(t)v, 0), \quad v \in \R^{2n-2}.
\]
Hence, $\Xi_s^{\rm loc}$ satisfies $\dot{\Xi}_s^{\rm loc}(t)=D_x X_{K_t^s}(0) \Xi_s^{\rm loc}(t)$ and $\Xi_s^{\rm loc}(0)={\rm Id}.$ 
By uniqueness, 
\[
\Xi_s^{\rm loc}(t)=D\phi_{K^s}^t(0).
\]

To find $\Xi_0^{\rm loc}(t),$ recall that $K \circ \Psi = 1/(f \circ G),$ where $G$ and $\Psi$ are as in \eqref{eq:functionG} and \eqref{eq:PSI}. 
Since $\Psi(0)=0,$ $d\Psi(0)={\rm Id},$ $dK(0)=dG(0)=0$ and $f(0)=f'(0)=1,$ we find
\[
D^2K(0)=
-D^2G(0)= 2 \pi {\rm Id_2} \oplus 0_2 \oplus (2\pi \varepsilon {\rm Id}_2)^{\oplus (n-3)}.
 \]
Thus, the linearized Hamiltonian equation at the origin is given by
\[
\dot{\eta}_1 = -2\pi i \eta_1, \quad \; \dot{\eta}_2=0, \quad  \;\dot{\eta}_j = -2\pi i \varepsilon \eta_j, \; \; j = 3, \ldots, n-1.
\]
Consequently,
\begin{equation}\label{eqLgamma0}
\Xi_0^{\rm loc}(t)=D\phi_K^t(0)=R(-t) \oplus {\rm Id}_2 \oplus R_\varepsilon(-t)^{\oplus (n-3)},
\end{equation}
where $R(t)=e^{2\pi it}$ and $R_\varepsilon(t)=e^{2\pi i \varepsilon t}.$

We  compare the perturbed and unperturbed linearized  flows along $\gamma$: We claim  
\begin{equation}\label{eq:claimsknd}
\Xi_s^{\rm loc}(t)=\Xi_0^{\rm loc}(t) \circ \phi_S^{s\chi(t)}, \quad 0 \leq t \leq 1.
\end{equation}
For $0 \leq t \leq T/2,$ differentiating \eqref{eq:later1} gives
\[
\Xi_s^{\rm loc}(t)=D\phi_{K^s}^t(0) = D\phi_K^t(0) \circ D\phi_S^{s \chi(t)}(0) = \Xi_0^{\rm loc}(t) \circ \phi_S^{s\chi(t)},
\]
where the last identity follows from the linearity of $\phi_S^t.$
By \eqref{eqLgamma0},  we have
\begin{equation}\label{eq:Gamma0T}
\Xi_0^{\rm loc}(T) = -{\rm Id}_2 \oplus {\rm Id}_2\oplus R_\varepsilon (-T)^{\oplus (n-3)}.
\end{equation}
Since $\Xi^{\rm loc}_0(T)$ acts by $\mp {\rm Id}$  on the first two coordinate planes, and $\phi_S^t$ acts trivially on the remaining coordinate planes, $\Xi^{\rm loc}_0(T)$ commutes with $\phi_S^t$ for every $t.$ 
Thus, by Lemma \ref{lem:P}, we obtain
\[
\Xi^{\rm loc}_s(T)=DP_s(0)=\phi_S^{s T/2} \circ \Xi^{\rm loc}_0(T) \circ \phi_S^{s T/2} = \Xi^{\rm loc}_0(T) \circ \phi_S^{sT}.
\]
Recall from \eqref{eq:sodg8oh} that $\phi_{K^s}^{T-t}=I_{n-1} \circ \phi_{K^s}^t \circ I_{n-1} \circ  P_s,$ $0 \leq t \leq T/2.$ Differentiating both sides gives
\begin{align*}
\Xi^{\rm loc}_s(T-t)&=I_{n-1} \circ \Xi^{\rm loc}_s(t) \circ I_{n-1} \circ \Xi^{\rm loc}_s(T)\\
&=\Xi^{\rm loc}_0(-t) \circ \phi_S^{-s \chi(t)} \circ \Xi^{\rm loc}_s(T)\\
&=\Xi^{\rm loc}_0(T-t) \circ \phi_S^{s(T-\chi(t))} \\
&= \Xi^{\rm loc}_0(T-t) \circ \phi_S^{s\chi(T-t)}.
\end{align*}
 Since $K_t^s$ is $T$-periodic, for $0\leq t\leq T,$ we find
\begin{align*}
    \Xi^{\rm loc}_s(t+T) &= \Xi^{\rm loc}_s(t) \circ \Xi^{\rm loc}_s(T)\\
    &= \Xi^{\rm loc}_0(t) \circ \phi_S^{s\chi(t)} \circ \Xi^{\rm loc}_0(T) \circ \phi_S^{sT}\\
    &= \Xi^{\rm loc}_0(t+T) \circ \phi_S^{s(\chi(t)+T)}\\
    &=\Xi^{\rm loc}_0(t+T) \circ \phi_S^{s\chi(t+T)}.
\end{align*}
This proves the claim.

To compute the indices of $\gamma,$ we compare $\mathfrak{T}_{\rm loc}$ with a trivialization over a capping disk. Choose a $\rho$-invariant capping disk $u \colon \mathbb{D} \to S^{2n-1}$ of $\gamma ,$ given by
\[
u(r e^{2\pi i t})=\cos(\frac{\pi}{2}r)z_1 + \sin (\frac{\pi}{2}r)e^{2 \pi i t}z_0, \quad 0 \leq r \leq 1, \; 0 \leq t \leq 1,
\]
 where  $z_1 \in {\rm Fix}(\rho)= S^{2n-1} \cap \R^n$ is orthogonal to $z_0.$  Recall that $z_0=(0,\ldots, 0,1)\in{\rm Fix}(\rho)\subset S^{2n-1}$ and   $\gamma(t)=e^{2\pi i t}z_0.$   
 Consider the smooth family of real symplectic vector bundles $u^*\xi_s \to \mathbb{D},$ $0 \leq s \leq \varepsilon'.$ By a standard parallel transport argument using an invariant unitary connection, we find a smooth family of  symmetric unitary trivializations  $\tilde{\mathfrak{T}}_s \colon \mathbb{D}\times \R^{2n-2} \to u^* \xi_s $ (cf. \cite[Lemma 3.10]{UrsJungsoo}).    
 Denote by $\mathfrak{T}_s \colon \R / \Z \times \R^{2n-2} \to \gamma ^*\xi_s$ the restriction of this family to the boundary. 
Abbreviate
\[
\Xi_{ s}(t):=\mathfrak{T}_s (  t)^{-1} D\phi_{\beta_s}^{t }(\gamma(0))|_{\xi_s} \mathfrak{T}_s (0), \quad t \in [0, 1].
\]
Then the  Conley--Zehnder index of $\gamma$ as a periodic orbit of $\beta_s$ is 
\[
\mu_{\rm CZ}(\gamma;\beta_s)= \mu_{\rm RS}(\Gamma_{\Xi_s},\Delta)-\frac{1}{2}\dim  \ker (\Xi_s(1)-{\rm Id}).
 \]
 To compare the two trivializations,
 we set $M_s(t):=\mathfrak{T}_{\rm loc }(t)^{-1} \circ \mathfrak{T}_s(t).$ Then
\[
\Xi_s(t)= M_s(t)^{-1} \Xi^{\rm loc}_s(t) M_s(0)=  M_s(t)^{-1} M_s(0) M_s(0)^{-1} \Xi^{\rm loc}_s(t)M_s(0).
\]
By homotopy, catenation and naturality of the Robbin--Salamon index, we find 
\[
\mu_{\rm RS}(\Gamma_{\Xi_s}, \Delta) = \mu_{\rm RS}(\Gamma_{\Xi_s^{\rm loc}}, \Delta)+\mu_{\rm RS}(\Gamma_{N_s},\Delta),   
\]
where $N_s(t):=M_s(t)^{-1}M_s(0).$ Moreover, since $M_s(1)=M_s(0),$ we have $\Xi_s(1)=M_s(0)^{-1}\Xi_s^{\rm loc}(1)M_s(0).$ It follows that
\[
\dim \ker (\Xi_s(1)-{\rm Id})=\dim \ker(\Xi_s^{\rm loc}(1)-{\rm Id}).
\]
Set $\tau_s:=\mu_{\rm RS}(\Gamma_{\Xi_s^{\rm loc}},\Delta)-\frac{1}{2}\dim \ker (\Xi_s^{\rm loc}(1)-{\rm Id}).$ The preceding identity gives
\[
\mu_{\rm CZ}(\gamma; \beta_s)=\tau_s+\mu_{\rm RS}(\Gamma_{N_s},\Delta).
\]
Since $\mu_{\rm CZ}(\gamma;\beta_0)= n-1$ by \cite[Lemma 5.2]{GM21}, and $\mu_{\rm RS}(\Gamma_{N_s},\Delta)$   is independent of $s,$ it remains to show that  $\tau_{\varepsilon'}-\tau_0=2.$ 
By \eqref{eq:floworS}, \eqref{eqLgamma0} and \eqref{eq:claimsknd} we have
\[
\Xi_s^{\rm loc}(t)=R(-t) U(s\chi(t)) \oplus U(s\chi(t)) \oplus R_\varepsilon(-t)^{\oplus(n-3)}.
\]
By catenation and product property and  Example \ref{exam:CZ}, we have
\[
\mu_{\rm RS}(\Gamma_{\Xi_s^{\rm loc}}, \Delta)=-2  +2\mu_{\rm RS}(\Gamma_{U_s},\Delta)-(n-3)=2\mu_{\rm RS}(\Gamma_{U_s},\Delta)-n+1,
\]
where $U_s(t):=U(s\chi(t)).$ Since $U_0$ is constant, $\mu_{\rm RS}(\Gamma_{U_0},\Delta)=0.$ 
It is easy to compute that $\mu_{\rm RS}(\Gamma_{U_s}, \Delta)=\frac{1}{2} $ for $s>0.$ 
Since $ \dim \ker ( \Xi_s^{\rm loc}(1)-{\rm Id})=2\dim \ker(U_s(1)-{\rm Id})$ is $4$ for $s=0$ and $2$ for $s>0,$ 
it follows that 
\[
\tau_s - \tau_0 = ( -n+2 - 1) - ( -n+1 -2)=2
\]
for $s>0.$ Consequently, $\mu_{\rm CZ}(\gamma)=n+1$ for $\beta_{\varepsilon'}.$ 

By relation \eqref{eq:CZI-I}, it remains to compute $\mu_{\rm RS}(\gamma).$
At $t = 0, T,$ 
we have
\begin{align*}
\mathfrak{T}_{\rm loc }(t) \circ I_{n-1} \circ M_s(t) &= d\rho(\gamma (t)) \circ \mathfrak{T}_{\rm loc } ( t) \circ M_s(t)\\
&= d\rho(\gamma (t)) \circ \mathfrak{T}_s(t)\\
&= \mathfrak{T}_s(t) \circ I_{n-1}\\
&= \mathfrak{T}_{\rm loc }(t) \circ M_s(t) \circ I_{n-1}.
\end{align*}
This in particular implies that $M_s(t)$ commutes with $I_{n-1}$ at $t=0,T.$  Hence, $M_s(0) L_0 = M_s(T)L_0= L_0,$ 
 where $L_0 = { \rm Fix}(I_{n-1})=\R^{n-1} \times \{0\}.$  Hence, 
 \[
  \Xi_s(t) L_0  = M_s(t)^{-1} \Xi^{\rm loc}_s(t) M_s(0)L_0 =    M_s(t)^{-1} \Xi^{\rm loc}_s(t) L_0
  \]
 for every $ t \in [0,T].$ Moreover, since $\phi_S^t$ fixes $L_0,$ the above claim gives $\Xi^{\rm loc}_s(t) L_0=\Xi^{\rm loc}_0(t)L_0$ for all $s$ and $t.$
 In particular, since $M_s(T)L_0=L_0,$ we have
 \[
 \Xi_s(T)L_0 \cap L_0=M_s(T)^{-1}(\Xi^{\rm loc}_0(T)L_0 \cap L_0).
 \] 
Since $0<\varepsilon <1,$ we have $R_\varepsilon(-T)\R \cap \R = e^{-i \pi \varepsilon}\R \cap \R =\{0\}.$
   Then by \eqref{eq:Gamma0T} we have $   \dim (\Xi_s(T) L_0 \cap L_0)= \dim (\Xi^{\rm loc}_0(T) L_0 \cap L_0)=2.$
Since $\Xi_s(0)={\rm Id},$ both $\dim(\Xi_s(0)L_0 \cap L_0)$ and $\dim (\Xi_s(T)L_0 \cap L_0)$ are independent of $s.$ Then by the homotopy invariance, we obtain
\[
\mu_{\rm RS}(\Xi_s|_{[0,T]}L_0, L_0)=\mu_{\rm RS}(\Xi_0|_{[0,T]}L_0, L_0).
\]
Thus, by Lemma \ref{lem:RSCZ},  $\mu_{\rm RS}(\gamma)$ remains unchanged under the perturbation.

Therefore, it suffices to compute $\mu_{\rm RS}(\gamma)$ as a symmetric periodic orbit of $R_\beta.$ 
From now on, we regard $\gamma$ as an orbit of $R_\beta.$ 
Since $\mu_{\rm CZ}(\gamma)=n-1,$  see \cite[Lemma 5.2]{GM21}, in view of \eqref{eq:CZI-I}, it suffices to show that $\mu_{\rm RS}(\gamma) = \hat{\mu}_{\rm RS}(\gamma).$ 
Since $d\Psi(0)={\rm Id},$ by the definition of $\Phi,$ we have $\mathfrak{T}_{\rm loc}(t)v=\sqrt{\pi}e^{2 \pi i t}(v,0), \; v \in \C^{n-1}.$ 
In particular, $\mathfrak{T}_{\rm loc}$ is complex linear. Since $\mathfrak{T}_0(t)$ is also complex linear, $M_0(t) = \mathfrak{T}_{\rm loc}(t)^{-1}\mathfrak{T}_0(t)$ is complex linear as well. Since $\Xi_0^{\rm loc}(t)$ is complex linear, $\Xi_0(t)$ is also complex linear. Hence, setting $L_1=i L_0,$ we have $\Xi_0(t) L_1=i \Xi_0(t)L_0.$ By the naturality, we then have $\mu_{\rm RS}(\Xi_0|_{[0,T]}L_1, L_1)=\mu_{\rm RS}(\Xi_0|_{[0,T]}L_0, L_0).$ 
Moreover, $\Xi_0(T)L_1 \cap L_1 = i (\Xi_0(T)L_0 \cap L_0).$ Thus, by Lemma \ref{lem:RSCZ}, we obtain 
$\mu_{\rm RS}(\gamma)=\hat{\mu}_{\rm RS}(\gamma)=(n-1)/2$
for $\beta,$ and 
hence $\mu_{\rm RS}(\gamma)=(n-1)/2$ for $\beta_{\varepsilon'}.$ This completes the proof.    
\end{proof}

\begin{remark}\label{rmk:byproduct}
    As shown in the proof of the preceding lemma, the index difference $\mu_{\rm RS}(\Gamma_{\Xi_s},\Delta)-\mu_{\rm RS}(\Gamma_{\Xi_s^{\rm loc}},\Delta)$ is independent of $s.$ Since $\mu_{\rm CZ}(\gamma)=n-1$ for $\beta=\beta_0$ and $\dim \ker(\Xi_0(1)-\rm Id)=4,$ we have
    \[
    \mu_{\rm RS}(\Gamma_{\Xi_s},\Delta)-\mu_{\rm RS}(\Gamma_{\Xi_s^{\rm loc}},\Delta) = (n-1) + 2 - (1-n) = 2n.
    \]
\end{remark}

\begin{lemma}\label{lem:inlast}
    There are a neighborhood of $\gamma$ and $\tau>0$ such that for sufficiently small $\varepsilon'>0,$ every periodic orbit $\eta$ of $R_{\beta_{\varepsilon'}},$ entirely contained in this neighborhood with period in $(1-\tau, 1+\tau)$ satisfies $\mu_{\rm CZ}(\eta) \geq n+1.$
\end{lemma}
\begin{proof} 
We argue as in the proof of \cite[Lemma 5.6]{GM21}.
Let $\eta$ be a periodic orbit of $R_{\beta_{\varepsilon'}}$ as in the statement and denote its period by $T_\eta.$ Since
\[
\int_\eta dt = \int_0^{T_\eta} dt(\dot{\eta}(s) )ds = \int_0^{T_\eta} dt ( R_{\beta_{\varepsilon'}}(\eta(u))) du,
\]
and  $R_{\beta_{\varepsilon'}}=\partial_t$ along $\gamma,$  we may   choose the  neighborhood of $\gamma$ and $\tau>0$ sufficiently small, so that $dt(R_{\beta_{\varepsilon'}})>0$ on this neighborhood and     $1 - \delta < \int_\eta dt < 1+\delta$ for some  $\delta \in (0,1).$    Since the integral is an integer, we have $\int_\eta dt =1.$
Thus, $\eta$ intersects $\{t=0\}$  precisely once, say at $(y,0).$ Since the first return map to $\{t=0\}$ on $S^{2n-1}$ is $ P_{\varepsilon'}^2,$ we have $ P_{\varepsilon'}^2(y)=y.$ If $y=0,$ then $\eta = \gamma,$ and hence the assertion of the lemma follows from Lemma \ref{lem:indexmgama}.

Assume that $y \neq 0. $ 
By continuous dependence on initial conditions and $s$, we may assume that $\phi^t_{K^s}(y)$ stays in a neighborhood of the origin where $\mathfrak{b} \equiv1$ and Lemma \ref{lem:P} holds for all $0 \leq s \leq \varepsilon'$ and $0 \leq t \leq1.$ Denote by $\mathcal{N}$ the chosen tubular neighborhood of $\gamma.$ Since $dt(R_{\beta_{\varepsilon'}})>0,$ we have the splitting
$TS^{2n-1}    = \ker dt  \oplus \R R_{\beta_{\varepsilon'}}  $ on $\mathcal{N}.$ 
Since $\iota_{R_{\beta_{\varepsilon'}}}d\beta_{\varepsilon'}=0$ and $d\beta_{\varepsilon'} |_{\ker dt}=d\lambda,$ the projection along the Reeb direction onto $\ker dt$ restricts to a symplectomorphism  ${\rm pr}\colon (\ker \beta_{\varepsilon'}, d\beta_{\varepsilon'}) \to (\ker dt, d\lambda).$ Since the coordinate vector fields $\partial_{q_1}, \partial_{p_1},\ldots, \partial_{q_{n-1}}, \partial_{p_{n-1}}$ form a symplectic frame of $(\ker dt, d\lambda),$ their inverse images under this projection provide a symplectic trivialization $\mathfrak{T}_{\mathcal{N}}$ of $\ker \beta_{\varepsilon'}$ over $\mathcal{N},$ given by
\[
\mathfrak{T}_\mathcal{N}(x,t)v:= {\rm pr}^{-1}_{(x,t)}(v,0)=(v,0)-\lambda(v)R_{\beta_{\varepsilon'}}(x,t), \quad v \in \R^{2n-2}.
\]
Since $\lambda$ vanishes at the origin, we have $\mathfrak{T}_\mathcal{N}(0,t)v=(v,0)=\mathfrak{T}_{\rm loc}(t)v,$ 
where  $\mathfrak{T}_{\rm loc} $ is as in the proof of Lemma \ref{lem:indexmgama}.  
Let $\kappa(t,x)$ denote the Reeb time satisfying
\[
\phi_{\beta_{\varepsilon'}}^{\kappa(t,x)}(x,0) = (\phi_{K^{\varepsilon'}}^t(x),t).
\]
Differentiating this identity with respect to $x$ at $y,$ we obtain
\[
D\phi_{\beta_{\varepsilon'}}^{\kappa(t,y)}(y,0)(v,0) + D_x \kappa(t,y)v \cdot R_{\beta_{\varepsilon'}}( \phi_{\beta_{\varepsilon'}}^{\kappa(t,y)}(y,0))=(D\phi_{K^{\varepsilon'}}^t(y)v,0)
\]
for $v \in \R^{2n-2}.$ Since the linearized Reeb flow preserves the Reeb direction, projecting along the Reeb direction onto $\ker dt,$ we obtain 
\[
{\rm pr}_{ (\phi_{K^{\varepsilon'}}^t(y),t)}D\phi_{\beta_{\varepsilon'}}^{\kappa(t,y)}(y,0)\mathfrak{T}_\mathcal{N}(y,0)v=(D\phi_{K^{\varepsilon'}}^t(y)v,0).
\]
Thus, by definition of $\mathfrak{T}_{\mathcal{N}},$ the linearized Reeb flow along $\eta$ is represented in the  trivialization $\mathfrak{T}_\mathcal{N}|_\eta$ by the path  
\[
\Psi_\eta^{\rm loc}(t):= D\phi_{K^{\varepsilon'}}^t(y), \qquad t \in [0,1].
\]
Since $\int_\eta dt=1,$  there is a homotopy  $\mathcal{H} \colon [0,1] \times S^1 \to \mathcal{N}$ from $\gamma$ to $\eta.$ 
As in the proof of \cite[Lemma 6.1]{GM21}, we extend a disk trivialization along $\gamma$  to a symplectic trivialization $\mathcal{T}$ of $\mathcal{H}^*\ker \beta_{\varepsilon'},$  inducing a disk trivialization along $\eta.$ Set 
\[
M_r( t):=  \mathfrak{T}_{\mathcal{N}}(\mathcal{H}(r,t))^{-1} \mathcal{T}(r,t), \quad N_r(t) := M_r(t)^{-1}M_r(0).
\]
 Since the loops $N_r,$ $r \in [0,1],$ form a homotopy with fixed endpoints, arguing as in the proof of Lemma \ref{lem:indexmgama} and using  Remark \ref{rmk:byproduct}, we see that the index shift from $\mathfrak{T}_\mathcal{N}|_{\eta}$ to $\mathcal{T}(1,\cdot)$ is $2n.$ 
Denote by $\Psi_\eta$ the symplectic path representing the linearized Reeb flow along $\eta$ in the disk trivialization $\mathcal{T}(1,\cdot).$ Then 
$\Psi_\eta(t)=M_1(t)^{-1}\Psi_\eta^{\rm loc}(t)M_1(0).$ Since $M_1(1)=M_1(0),$  we have $\Psi_\eta(1)=M_1(0)^{-1}\Psi_\eta^{\rm loc}(1)M_1(0),$ implying that
 \[
 \dim \ker (\Psi_\eta(1)-{\rm Id})=\dim \ker (\Psi_\eta^{\rm loc}(1)-{\rm Id}).
 \]
 Hence, we obtain
 \begin{align*}
     \mu_{\rm CZ}(\eta)&=\mu_{\rm RS}(\Gamma_{\Psi_\eta}, \Delta)-\frac{1}{2}\dim \ker (\Psi_\eta(1)-{\rm Id})\\
     &= \mu_{\rm RS}(\Gamma_{\Psi_\eta^{\rm loc}},\Delta)-\frac{1}{2}\dim \ker (\Psi_\eta^{\rm loc}(1)-{\rm Id})+2n.
 \end{align*}
Thus, it suffices to show that
\[
\mu_{\rm RS}(\Gamma_{\Psi_\eta^{\rm loc}},\Delta)-\frac{1}{2}\dim \ker (\Psi_\eta^{\rm loc}(1)-{\rm Id}) \geq 1-n.
\]

We now claim that   $y_1=0.$ 
Later we will use this claim to split $\Psi_\eta^{\rm loc}$ into two symplectic blocks.
To prove the claim, we first  describe the first return map $P=\phi_K^T$ in the coordinates of Lemma \ref{lem:coordinateham} (cf.   \cite[Lemma 6.6(i)]{GM21}).
Since $K$ is invariant under rotations in each coordinate plane, we may write $K(x)=k(F(x_1), \ldots, F(x_{n-1}))$ for some smooth function $k $ near the origin. Let $x(t)=\phi_K^t(x).$ The Hamiltonian equations give
\[
\dot{x}_j(t)=-2\pi i \partial_j k(F(x_1(t)), \ldots, F(x_{n-1}(t))) x_j(t), \quad j=1, \ldots, n-1.
\]
Since
\[
\frac{d}{dt}F(x_j(t))= 2\pi\, {\rm Re}(\overline{x_j(t)}\dot{x}_j(t))= 2\pi \, {\rm Re}(-2 \pi i \partial_jk \lvert x_j(t)\rvert^2)=0,
\]
$F(x_j(t))$ is independent of $t$ for every $j.$ Thus, setting 
\[
\nu_j(x):=\pi \partial_j k( F(x_1),\ldots, F(x_{n-1})), \quad j = 1, \ldots, n-1.
\]
we obtain 
\begin{equation}\label{eq:xjj}
x_j(t)=e^{-2 i \nu_j(x) t}x_j. 
\end{equation}
In particular, taking $t=T=\frac{1}{2},$ we have 
\begin{equation}\label{eqPcoorda}
P(x)= ( e^{-i \nu_1(x)}x_1, \ldots, e^{-i \nu_{n-1}(x)}x_{n-1}).
\end{equation}
We now compute $\nu_1.$ Let $z =\Psi^{-1}(x)$ and write $g=G(z),$ where $\Psi$ and $G$ are as in \eqref{eq:PSI} and \eqref{eq:functionG}, respectively. Using the definitions of $K,F$ and $G,$ we compute
\[
\left( \frac{f(g)}{f'(g)}-g+F(z_2)^2\right) \nabla_{x_1}K = 2\pi x_1.
\]
Since $\nabla_{x_1}K=2\pi \partial_1 k(F(x_1), \ldots, F(x_{n-1})) x_1 = 2\nu_1(x)x_1,$ we obtain
 \[
 \nu_1(\Psi(z)) = \frac{\pi}{   f(g)/ f'(g) - g +F(z_2)^2}  .
\]
  For $z \neq 0$ sufficiently close to the origin, we have $-r_0<g<0.$ By strict convexity of $f,$ we have $f(g)>f(0)+f'(0)g=1+g>0.$ Since $0<f'(g)<1,$ 
  \[
  \frac{f(g)}{f'(g)} - g +F(z_2)^2 > f(g) -g>1.
  \]
Thus, $\nu_1(x)<\pi$ for $x \neq 0$ near the origin. Since $\nu_1(0)=\pi,$ by continuity we find
\[
\frac{\pi}{2}<\nu_1(x)<\pi
\]
for every $x \neq 0$ sufficiently close to the origin.

Let $0 \leq s \leq \varepsilon'.$ By Lemma \ref{lem:P}, the first coordinate of $P_s(x)$ is given by
\[ 
  U(sT/2)  e^{-i \nu_1( \phi_S^{sT/2}(x))} U(sT/2)x_1,
\]
see   \eqref{eq:floworS}.  For a nonzero vector $v=(q,p),$ we take a continuous argument $\theta(t):={\rm arg}(U(t) v) = {\rm arg} ( q - t p +ip).$ Since 
\[
\theta'(t) =\frac{p^2}{ (q-tp)^2+p^2} \in [0,1],
\]
we have $0 \leq \theta(t)-\theta(0) \leq t$ for $t \geq 0.$
Since $\pi/2 <\nu_1(\phi_S^{sT/2}(x) )<\pi,$  for $x_1 \neq 0,$ the change of the argument of the first coordinate under $P_s$ is contained in $( -\pi, -\pi/2+sT).$ Taking $\varepsilon'>0$ sufficiently small, so that $sT \leq \varepsilon'T <\pi/2,$ we see that this interval lies in $(-\pi,0).$  Assume by contradiction that $y_1\neq0.$ Since the first coordinate of $P_{\varepsilon'}(y)$ is nonzero, the change of the argument of the first coordinate under  $P_{\varepsilon'}$ lies in $(-\pi,0)$ at both $y$  and $P_{\varepsilon'}(y).$ Hence,  the total change under $P_{\varepsilon'}^2$ lies in $(-2\pi,0).$ However, since $y$ is a fixed point of $P_{\varepsilon'}^2,$ this change should be an integer multiple of $2\pi,$ a contradiction. We conclude that  $y_1 =0.$

Let $A(x_1, \ldots, x_{n-1})=(-x_1, x_2, \ldots, x_{n-1}).$ 
Since $y_1=0,$ we have $A(y)=y.$
Since $K$ and $S$ are $A$-invariant and the cutoff function $\mathfrak{b}$ is identically one near the origin, we see that $K_t^s$ is $A$-invariant near the origin. Then we have $\phi_{K^s}^t \circ A = A \circ \phi_{K^s}^t,$ and hence $D\phi_{K^s}^t(y) \circ A = A \circ D\phi_{K^s}^t(y).$ This implies that $D\phi_{K^s}^t(y)$ preserves each eigenspace of $A,$  namely, $\ker (A+{\rm Id}) = \R^2 \times \{ 0 \}$ and $\ker(A-{\rm Id})=\{0 \}\times \R^{2n-4}.$ 

Let $x=(0,x_2,\ldots, x_{n-1}).$
Since $P $ commutes with $A,$ by the same argument, $DP(x)$ preserves the first coordinate plane $\R^2 \times \{ 0 \}$. 
Differentiating the first coordinate of $P$ (see \eqref{eqPcoorda}) in the direction of $v=(v_1,0,\ldots, 0)$ yields $DP(x)v=(e^{-i \nu_1(x)}v_1,0,\ldots, 0).$ 
Thus, the restriction $DP(x)|_{\R^2 \times \{ 0 \}} $  is the rotation by the angle $-\nu_1(x).$ The first coordinate of $\phi_S^{sT/2}(x)$ vanishes as well. Thus, the linearity of $\phi_S^{sT/2}$ and  Lemma \ref{lem:P} show  that   the restriction  $DP_s(x)|_{\R^2 \times \{ 0 \}}$ is  
\[
DP_s(x)|_{\R^2 \times \{ 0 \}}\colon v_1 \mapsto U({sT/2})   e^{- i \nu_1(  \phi_S^{sT/2}(x))} U({sT/2})v_1 .
\]
Since $P_s$ is a local diffeomorphism that fixes the origin and preserves the subspace $\{x_1=0\},$ both $y$ and $P_s(y)$ are nonzero, and their first coordinates are zero. By $T$-periodicity, we have $D\phi_{K^s}^1(y)=D(P_s^2)(y)= DP_s (P_s(y)) \circ DP_s(y).$ By the same argument as above, the total change in the argument of the first coordinate of every nonzero vector in the first coordinate plane under $D(P_s^2)(y)$ lies in $(-2\pi,0).$ Therefore, the restriction $D(P_s^2)(y)|_{\R^2 \times \{0\}} $  has no eigenvalue $1.$

Write
 $D\phi_{K^s}^t(y)=\Psi_s^-(t) \oplus \Psi_s^+(t)$ 
with respect to the decomposition $\R^{2n-2}=\ker(A+{\rm Id})\oplus \ker(A-{\rm Id}).$ 
Differentiating the formula for $x_1(t),$  see \eqref{eq:xjj}, at $x=y$ (recall that $y_1=0$) yields 
\[
\Psi_0^-(t)=e^{-2i\nu_1(y)t}, \quad t \in [0,1].
\]
Recall that  $-2\pi < -2 \nu_1(y) <0.$   Since $\Psi_s^-(1)$ has no eigenvalue $1$ for every $s \in [0,\varepsilon'],$ by homotopy invariance we have
\[
\mu_{\rm RS}(\Gamma_{\Psi_s^-},\Delta)=\mu_{\rm RS}(\Gamma_{\Psi_0^-}, \Delta)=-1, \qquad 0 \leq s \leq \varepsilon',
\]
where the last identity follows from   Example \ref{exam:CZ}.

Since $K_t^{\varepsilon'}$ converges to $K$ as $\varepsilon'\to0,$ $\Psi_{\varepsilon'}^+(t)$   converges to $\Psi^+(t):={\rm Id}_2 \oplus R_\varepsilon(-t)^{\oplus (n-3)} $  as $(y,\varepsilon')\to (0,0),$ see \eqref{eqLgamma0}.
By product property and  Example \ref{exam:CZ},  
\[
\mu_{\rm RS}(\Gamma_{\Psi^+},\Delta)= \mu_{\rm RS}(\Gamma_{\rm Id_2}, \Delta) +(n-3)\mu_{\rm RS}(\Gamma_{R_\varepsilon(-t)}, \Delta) = -n+3.
\]
We also have $\dim \ker (\Psi^+(1)-{\rm Id})=2.$
Set $n^+_{\varepsilon'}:=\dim \ker (\Psi_{\varepsilon'}^+(1)-{\rm Id}).$ By the lower-semicontinuity of the spectral flow extension of the Robbin--Salamon index (see the proof of Lemma \ref{lem:RSCZ} with ${\rm Id}\oplus \Psi^+_{\varepsilon'}$ and ${\rm Id}\oplus \Psi^+$ instead of $\Xi_\gamma$ and  $\Delta$ instead of $L_0$), we obtain for $(y,\varepsilon')$ sufficiently close to $(0,0)$,
\[
\mu_{\rm RS}(\Gamma_{\Psi_{\varepsilon'}^+},\Delta) - \frac{1}{2}n_{\varepsilon'}^+ \geq \mu_{\rm RS}(\Gamma_{\Psi^+},\Delta)-\frac{1}{2}\dim \ker (\Psi^+(1)-{\rm Id})=2-n.
\]
Recall that $\Psi_\eta^{\rm loc}(t) =\Psi_{\varepsilon'}^-(t)\oplus \Psi_{\varepsilon'}^+(t).$
Since $\Psi_{\varepsilon'}^-(1)$ has no eigenvalue $1,$ we have $\dim \ker(\Psi_\eta^{\rm loc}(1)-{\rm Id})=n_{\varepsilon'}^+.$
Thus, by product property we have
\begin{align*}
\mu_{\rm RS}(\Gamma_{\Psi_\eta^{\rm loc}},\Delta) - \frac{1}{2} \dim \ker(\Psi_\eta^{\rm loc}(1)-{\rm Id}) &= \mu_{\rm RS}(\Gamma_{\Psi^-_{\varepsilon'}},\Delta)+\mu_{\rm RS}(\Gamma_{\Psi^+_{\varepsilon'}},\Delta) - \frac{1}{2}n_{\varepsilon'}^+\\
&\geq 1-n.
\end{align*}
This completes the proof.
\end{proof}

To complete the proof of Theorem \ref{thm:main1} (1), we argue as in \cite[p.~1224]{GM21}. If a periodic orbit $\eta$ of $R_{\beta_{\varepsilon'}}$ is sufficiently close to a periodic orbit of $R_\beta$ different from $\gamma,$ then $\mu_{\rm CZ}(\eta) \geq n+1$ by the lower semi-continuity and \cite[Lemma 5.2]{GM21}.  If $\eta$ is close to $\gamma, $    the same conclusion follows from Lemma \ref{lem:inlast}  with equality for $\eta=\gamma$ by Lemma \ref{lem:indexmgama}. Also, if $\eta$ is not close to any periodic orbit of $R_\beta,$ then its period must be very large by compactness and the smooth convergence of $R_{\beta_{\varepsilon'}}$ to $R_\beta.$ 
Thus index-positivity of $\beta,$ which persists uniformly under sufficiently small perturbations,  implies that $\mu_{\rm CZ}(\eta) \geq n+1.$ Consequently,   the contact form $\beta_{\varepsilon'}$ is dynamically convex for every sufficiently small $\varepsilon'>0.$ On the other hand, by Lemma \ref{lem:indexmgama}, the periodic orbit $\gamma$ satisfies $\mu_{\rm RS}(\gamma)=(n-1)/2  .$ Summarizing, $(S^{2n-1}, \beta_{\varepsilon'}, \rho)$ is dynamically convex, but not real   dynamically convex. This finishes the proof.



\subsection{Real dynamically convex, but not dynamically convex}\label{sec:RDCNOTDC}

We prove Theorem \ref{thm:main1} (2). For $n \geq2,$ we construct a real contact manifold $(S^{2n-1}, \alpha, \rho)$  that is real dynamically convex  but not   dynamically convex  by perturbing      $(S^{2n-1}, \alpha_0, \rho),$   using  the argument in \cite[Section 2.2]{Bour}. See also \cite[Section 2.4]{KKK} and \cite{Kimbiggerone}.





Take $p \in  \C \mathbb{P}^{n-1} \setminus {\rm Fix}(\hat{\rho})   $ and choose   a Darboux chart $(\mathcal{U}, w_j=x_j+iy_j)$ centered at $p.$ After shrinking $\mathcal{U},$ we may assume that 
\[
 \mathcal{U} \cap \hat{\rho}(\mathcal{U})=\emptyset, \qquad  (\mathcal{U} \cup \hat{\rho}(\mathcal{U}) ) \cap {\rm Fix}(\hat{\rho})=\emptyset.
 \]
Define a $\hat{\rho}$-invariant function $\hat{f} \colon \C\mathbb{P}^{n-1} \to (0, \infty)$ as follows. We  set $\hat{f} \equiv 1$ on a small neighborhood of ${\rm Fix}(\hat{\rho})$ and 
\[
\hat{f}(w) = 1+ \frac{3\pi}{2} \lvert w_1 \rvert^2+\frac{\pi}{2}\sum_{j=2}^{n-1}   \lvert w_j \rvert^2   
\] 
near $p$ in  $\mathcal{U}.$ We then extend it smoothly  to a positive $\hat{\rho}$-invariant function on $\C \mathbb{P}^{n-1}$ by multiplying the quadratic part by a nonnegative cutoff function supported in $\mathcal{U},$ and equal to one near $p,$ reflecting it to $\hat{\rho}(\mathcal{U})$ and setting $\hat{f}=1$ elsewhere.
In particular, $p$ is a critical point of $\hat{f}$ and  $\hat{f}( \hat{\rho}(w))=\hat{f}(w),$ $ w \in \mathcal{U}.$

\begin{figure}[h]
\begin{center}
\begin{tikzpicture}[scale=0.43]
  \begin{scope}[rotate=-45]
 \draw[thick] (-0.2,2.1) to (-0.2, 4.5);
  \draw [thick] ( -2 ,0) arc ( 180:105:2cm and  2cm);
  \draw [thick] ( -2 ,0) arc ( 180:225:2cm and  2cm);

  \draw[thick] (-0.2, 2.1) to [out=270, in=20](-0.55, 1.92);
\draw[thick] (-0.2, 4.5) to [out=90, in=180] (0, 4.7);
\begin{scope}[xscale=-1]
 \draw[thick] (-0.2,2.1) to (-0.2, 4.5);
 \draw[thick] (-0.2, 2.1) to [out=270, in=20](-0.55, 1.92);
\draw[thick] (-0.2, 4.5) to [out=90, in=180] (0, 4.7);
\end{scope}
 \draw   (-0.2, 3.5)  arc ( 180:360:0.2cm and  0.08cm);
   \draw[densely dotted]   (-0.2, 3.5)  arc ( 180:0:0.2cm and  0.08cm);
 
 \end{scope}
\begin{scope}[yscale=-1]
 \begin{scope}[rotate=-45]
 \draw[thick] (-0.2,2.1) to (-0.2, 4.5);
  \draw [thick] ( -2 ,0) arc ( 180:105:2cm and  2cm);
  \draw [thick] ( -2 ,0) arc ( 180:225:2cm and  2cm);

  \draw[thick] (-0.2, 2.1) to [out=270, in=20](-0.55, 1.92);
\draw[thick] (-0.2, 4.5) to [out=90, in=180] (0, 4.7);
\begin{scope}[xscale=-1]
 \draw[thick] (-0.2,2.1) to (-0.2, 4.5);
 \draw[thick] (-0.2, 2.1) to [out=270, in=20](-0.55, 1.92);
\draw[thick] (-0.2, 4.5) to [out=90, in=180] (0, 4.7);
\end{scope}
 \draw   (-0.2, 3.5)  arc ( 180:360:0.2cm and  0.08cm);
   \draw[densely dotted]   (-0.2, 3.5)  arc ( 180:0:0.2cm and  0.08cm);
 
 \end{scope}
\end{scope}

\node at (2,3) {$\gamma_p$};
\node at (5.1,-2.0) {$\rho(\gamma_p)=\gamma_{\hat{\rho}(p)}$};

  \draw [thick] ( 2 ,0) arc ( 0:38:2cm and  2cm);
\begin{scope}[yscale=-1]
  \draw [thick] ( 2 ,0) arc ( 0:38:2cm and  2cm);
\end{scope}

\draw[dashed] (-6,0) to (6,0);
\node at (7.3,0) {$\mathrm{Fix}(\rho)$};
  \draw   (-2,0)  arc ( 180:360:2cm and  0.5cm);
  \begin{scope}[yscale=-1]
 \draw[densely dotted]   (-2,0)  arc ( 180:360:2cm and  0.5cm);
\end{scope}
    \end{tikzpicture}
\end{center}
\caption{The star-shaped hypersurface  $\Sigma_f$}
\label{Fig:counter111}
\end{figure}
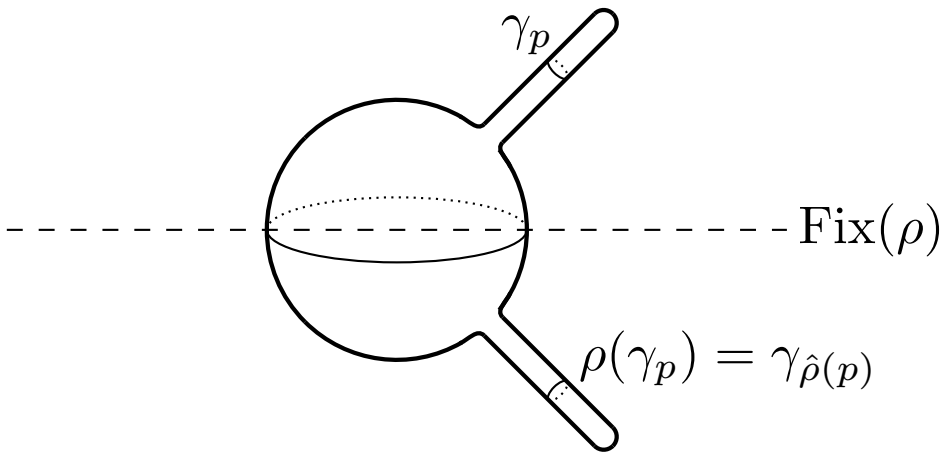

Let $f \colon S^{2n-1} \to (0, \infty)$ be the lift of $\hat{f},$ which is $\rho$-invariant.
Set $\alpha:=f \alpha_0,$   a contact form on $S^{2n-1}$ defining the same contact structure  $\xi = \ker \alpha_0=\ker \alpha.$ By construction,
 $(S^{2n-1}, \alpha, \rho)$ is a real contact manifold. This is strictly contactomorphic to the symmetric star-shaped hypersurface 
$\Sigma_f = \{ \sqrt{ {f(z)}/{\pi}}\,z \mid z \in S^{2n-1}\}$  equipped with the contact form $\lambda_0|_{\Sigma_f}.$  See Figure \ref{Fig:counter111}. 

Since $\hat{f}\equiv 1$ near ${\rm Fix}(\hat{\rho}),$   we have  $\alpha = \alpha_0$ and hence $R_\alpha = R_{\alpha_0} $ near $\mathcal{M}.$ Every symmetric orbit passes through ${\rm Fix}(\rho) \subset \mathcal{M},$ and Hopf flow preserves $\mathcal{M}.$ 
Therefore, by Lemma \ref{lem:symmHopffibersdd} and uniqueness of solutions,  every symmetric periodic orbit on $(S^{2n-1}, \alpha, \rho)$ is a parametrized symmetric Hopf fiber, possibly multiply-covered.   In particular, the two Robbin--Salamon indices of symmetric periodic orbits remain the same under the perturbation. 
Therefore, by \cite[Theorem 4.5]{ETDS} applied to the standard sphere, $(S^{2n-1}, \alpha, \rho)$  is real dynamically convex. 

We now look at the Hopf fiber over $p,$ denoted by $\gamma_p=\Pi^{-1}(p).$ Since $p \notin {\rm Fix}(\hat{\rho}),$  it is not symmetric,  see   Lemma \ref{lem:symmHopffibersdd}. By a direct computation, we obtain the following assertion.

\begin{lemma}\label{lem:Rvf}
    The two Reeb vector fields $R_\alpha$ and $R_{\alpha_0}$ satisfy
    \[
    R_{\alpha} = \frac{1}{f}R_{\alpha_0}+ (d\Pi|_{\xi})^{-1}( X_{-1/\hat{f}}\circ \Pi),
    \]
    where $X_{-1/\hat{f}}$ is the Hamiltonian vector field of the   function $-1/\hat{f}$ on $(\C\mathbb{P}^{n-1}, \omega_{\rm FS}).$
\end{lemma}

 Since $p$ is a critical point of $\hat{f} $  and satisfies $\hat{f}(p)=1,$ by Lemma \ref{lem:Rvf},  $R_{\alpha} = R_{\alpha_0}$
along $\gamma_p,$ implying that $\gamma_p$ is a periodic orbit of $R_\alpha$ of minimal period $1.$

 \begin{lemma} The Conley--Zehnder index of   $\gamma_p$ is equal to $n-1.$ 
 \end{lemma}
\begin{proof} When defining $\hat{f},$ we may choose the Darboux chart, so that its differential at $p$ is complex linear, by composing it with a linear symplectomorphism if necessary. 

Choose the   parametrization $\gamma_p(t) =e^{2 \pi i t}z_0,\; 0 \leq t \leq 1,$ for some $z_0 \in \Pi^{-1}(p).$ For each $j=1, \ldots, n-1,$ we define the subspace $P_j \subset  \xi_{z_0}$ by requiring that
\[
v \in P_j \quad \Leftrightarrow \quad d\Pi ( z_0)v  \in \hat{P}_j :={\rm span} \{\partial_{x_j}, \partial_{y_j} \} \subset T_p \C \mathbb{P}^{n-1}.
\]
Since $d\Pi(z_0)|_{\xi_{z_0}}$ is complex linear and symplectic, $P_j$ are mutually orthogonal complex lines. Take a unit vector $v_j \in P_j, $ so that $P_j =\C v_j= {\rm span}\{ v_j, J_0 v_j\}.$  
We define   a smooth capping disk of $\gamma_p$ by
\[
u(r, \theta) = \cos  r \cdot v_1 + \sin r  \cdot e^{i \theta} z_0, \quad  0 \leq r \leq \frac{\pi}{2}, \; \theta \in \R / 2 \pi \Z.
\]
For each $(r, \theta),$  set $X(r, \theta):= - \sin r \cdot e^{-i \theta} v_1 + \cos r \cdot z_0 \in \xi_{u(r, \theta)}.$ 
Then $X, v_2, \ldots, v_{n-1}$ form a unitary frame of $u^*\xi$ with respect to the standard inner product on $\C^n.$ Since $d\alpha|_{\xi}=(f/\pi)d\lambda_0|_{\xi},$ it follows that   $\sqrt{ {\pi}/{ (f \circ u)}}\{ X, J_0X, v_2, J_0v_2, \ldots, v_{n-1}, J_0 v_{n-1} \}$ 
provides a symplectic trivialization of  $u^*\xi.$ This, restricted to the boundary $r=\pi/2,$   yields the trivialization along $\gamma_p$  
\begin{equation}\label{eq:trival}
\sqrt{\pi}\{ - e^{-2\pi it } v_1, - e^{-2\pi i t}J_0 v_1, v_2, J_0v_2, \ldots, v_{n-1}, J_0 v_{n-1}\}.
\end{equation}

Near $p,$  the  Hamiltonian equation of $-1/\hat{f}$ is given by
\[
\begin{pmatrix} \dot{x}_j \\ \dot{y}_j \end{pmatrix} = \frac{a_j}{\hat{f}(w)^2} \begin{pmatrix} y_j \\ - x_j \end{pmatrix}, \;\; j = 1, \ldots, n-1,
\]
 where $(a_1, a_2, \ldots, a_{n-1})=(3\pi,\pi, \ldots, \pi).$  Linearizing this equation at $w=0$ gives 
 \[
 \begin{pmatrix} \dot{\xi}_j \\ \dot{\eta}_j \end{pmatrix} =  a_j \begin{pmatrix} \eta_j \\ - \xi_j \end{pmatrix}, \;\; j=1,\ldots, n-1.
 \]
In the notation $\zeta_j = \xi_j + i \eta_j,$ this is written as  $\dot{\zeta}_j = -  i a_j   \zeta_j,$ and hence  we obtain  $\zeta_j(t) = e^{- i a_j t } \zeta_j(0),$  
the rotation by angle $ -  a_j t $ on the plane $\hat{P}_j,$   denoted by $R^{(j)}_{- a_j t}.$

Denote by $\psi^t$ the Hamiltonian flow of $- 1/\hat{f}.$ By Lemma \ref{lem:Rvf}, we have $d\Pi(R_{\alpha}) = X_{-1/\hat{f}} \circ \Pi,$ and hence $\Pi \circ \phi_R^t = \psi^t \circ \Pi.$ Since $\Pi(z_0)=p$ and $\phi_R^t(z_0)=\gamma_p(t),$ differentiating this identity at $z_0,$ we obtain
\[
d\Pi( \gamma_p(t)) \circ d\phi_R^t(z_0) = d\psi^t(p) \circ d \Pi (z_0).
\]
It follows that
\[
d\phi_R^t(z_0)|_{\xi_{z_0}} = \left( d\Pi(\gamma_p(t))|_{\xi_{\gamma_p(t)}}\right)^{-1} \circ d\psi^t(p)  \circ d\Pi(z_0) |_{\xi_{z_0}}.
\]
Since $d\Pi(\gamma_p(t)) (e^{2 \pi it}v)=d\Pi(z_0)v, \; \forall v \in \xi_{z_0}$ and $d\psi^t(p)|_{\hat{P}_j} = R^{(j)}_{-a_jt },$ we then obtain
\[
d\phi_R^t(z_0)|_{P_j} =    R^{(j)}_{(2\pi-a_j)t }, \quad j = 1, \ldots, n-1.
\]
In view of  the trivialization \eqref{eq:trival}, the angle in the first block is $(4\pi-a_1)t$ and in the other blocks it is $(2\pi-a_j)t.$ Thus we obtain the path of $(2n-2) \times (2n-2)$ symplectic matrices
\[
\Psi(t) = R_{\pi t}^{(1)} \oplus \cdots \oplus R_{\pi t}^{(n-1)}, \quad 0 \leq t \leq 1.
\]
Consequently, by the product property of $\mu_{\rm RS}$ and Example \ref{exam:CZ}, we have
\[
\mu_{\rm CZ}(\gamma_p)=n-1.
\]
This finishes the proof.
\end{proof}

Therefore,   the contact manifold $(S^{2n-1}, \alpha)$ is not dynamically convex. 
This completes the proof of Theorem \ref{thm:main1} (2).



\bibliographystyle{abbrv}
\bibliography{mybibfile}

\end{document}